\documentclass[10.5pt]{article}
\usepackage{amsmath}
\usepackage{amsfonts}
\usepackage{graphicx}
\usepackage{amssymb}
\usepackage{dsfont}
\usepackage{mathrsfs}
\usepackage{enumitem}
\usepackage{color}

\allowdisplaybreaks[4]

\newtheorem{proposition}{Proposition}[section]

\newtheorem{definition}{Definition}[section]
\newtheorem{theorem}{Theorem}[section]
\newtheorem{lemma}{Lemma}[section]
\newtheorem{remark}{Remark}[section]
\newtheorem{problem}{Problem}[section]
\newtheorem{assumption}{Assumption}[section]

\def\proof{\noindent{\bf Proof.} }
\def\qed{{\hfill $\Box$ \bigskip}}
\newenvironment{keywords}{{\bf Key words: }}{}

\def\d{\mathrm d}

\begin{document}

\title{Linear quadratic mean-field teams with sub-diffusions}

\author{Xinwei Feng$\;^{a,1}$, Zhe Meng$\;^{a}$  \bigskip
\\{\small ~$^{a}$Zhongtai Securities Institute for Financial Studies, Shandong University, Jinan, Shandong
250100, China}}

\renewcommand{\thefootnote}{\fnsymbol{footnote}}

\renewcommand{\thefootnote}{\arabic{footnote}}
\footnotetext[1]{{\scriptsize
The work of Xinwei Feng is partially supported  by National Key Research and Development Program of China (2023YFA1008701), the National Natural Science Foundation of China (No.12371148, 12431017).}}
\renewcommand{\thefootnote}{\fnsymbol{footnote}}
\footnotetext{\textit{{\scriptsize E-mail:}}{\scriptsize xwfeng@sdu.edu.cn (Xinwei\ Feng).}}

\date{ }
\maketitle

\begin{abstract}
   In this paper, we investigate a class of linear-quadratic mean-field team problems involving a large number of weakly coupled agents, whose dynamics are driven by non-Markov sub-diffusions. The decentralized strategies and consistency condition are characterized by a system of mean-field forward-backward stochastic differential equations (FBSDE) driven by sub-diffusions. By means of a discounting method, we further establish the existence and uniqueness of the solution to the coupled mean-field FBSDE system. We also establish the existence and uniqueness of solutions to the forward stochastic differential equation and the backward stochastic differential equation driven by sub-diffusions under monotonicity conditions. Finally, we prove the asymptotic optimality of the decentralized strategies.
\end{abstract}


\section{Introduction}
Many practical systems, such as financial markets, transportation networks, multi-agent reinforcement learning systems, and swarm robotics, involve a large number of interacting agents whose dynamics depend not only on their individual states and controls but also on the collective behavior of the population.
Such systems are typically characterized by weak coupling, whereby the influence of any individual agent on the population is relatively small, while the collective behavior can significantly affect the dynamics of each agent.
As the population size increases, directly accounting for the interactions among all agents leads to substantial analytical and computational challenges. To address these challenges,  Huang, Malhamé, and Caines \cite{HMC2006} and, independently, Lasry and Lions \cite{LL2007} developed the modern theory of mean-field games from different perspectives, providing fundamental frameworks for the study of large-population systems. The former introduced the Nash certainty equivalence principle to analyze large-population stochastic dynamic games, while the latter established a systematic analytical framework for mean-field games. Since then, mean-field methods have become an important tool for studying large-population systems and have further promoted the development of large-population stochastic control theory; see, for example, \cite{Cardaliaguet, CDLL, CD2013, Fisher, HCM2007, HCM2012, NCMH}.

Within the framework of mean-field stochastic control, two main research directions have emerged: mean-field games (MFG) and mean-field teams (MFT). MFG primarily studies competitive behaviors among agents in large-population systems, where each agent aims to minimize its own cost, and the resulting equilibrium is characterized by a Nash equilibrium. The theory of MFG has been extensively developed in various directions, including linear-quadratic models \cite{BP, BFH2021, BSYS2016, HHN2018}, heterogeneous agents \cite{CK2017, FHH2022, Huang2010, NH, NC2013}, convergence analysis \cite{Lacker, NST}, and applications in economics and finance \cite{CF, CS2015, LZ}. In contrast, MFT focuses on cooperative decision-making, where all agents jointly seek to minimize an overall social cost. In this setting, a perturbation of an individual agent's control affects not only its own state and cost but also the states of other agents and the social cost through the population mean. Thus, the construction of decentralized strategies in MFT requires careful consideration of the indirect effects of individual control variations on the other agents, in addition to their direct effects on the agent itself. In particular, Feng, Hu, and Huang \cite{FHH2023} developed a unified framework for linear-quadratic-Gaussian MFT, covering homogeneous, heterogeneous, and quasi-exchangeable populations. Related studies can also be found in \cite{FHQ2022, HWY2019, QHX, SLM, WZZ, WZ2017}.

Despite the significant progress in linear-quadratic mean-field stochastic control, existing theories have been developed predominantly for stochastic dynamical systems driven by classical Brownian motions. However, random perturbations in many practical systems do not necessarily exhibit the standard diffusive behavior described by Brownian motion. For instance, particle motion in complex media, anomalous transport, and stochastic processes with non-exponential waiting times may exhibit sub-diffusive behavior, characterized by slower-than-Brownian diffusion and temporal dependence. 
Such phenomena cannot be adequately captured by classical Brownian-driven models.

A typical sub-diffusion process can be formulated as a time-changed Brownian motion through an inverse subordinator. Specifically, let $W$ be a standard Brownian motion and let $L$ be the inverse of a subordinator. The time-changed process $W(L_t)$ is generally non-Markovian, with its evolution governed by the random internal clock $L_t$ rather than progressing uniformly in physical time $t$. This random time change provides a natural framework for describing certain stochastic systems exhibiting anomalous diffusion and non-Markovian temporal behavior. Extensive research has been devoted to sub-diffusion and the associated time-fractional differential equations; see, for example, \cite{NMN2009, Chen2017, CKW2018, CKKW2020, M2010, MS2004, MS2014}.

In recent years, stochastic differential equations (SDE) driven by sub-diffusions and their optimal control problems have attracted increasing attention. 
In particular, Zhang and Chen \cite{ZC2} established the existence and uniqueness of solutions to fully coupled forward-backward stochastic differential equations (FBSDE) driven by sub-diffusions. They also developed stochastic maximum principles for both SDE and fully coupled FBSDE driven by sub-diffusions  \cite{ZhangChen2023, ZC3, ZCerrata}. Furthermore, Hao, Shi, and Zhang \cite{HSZ} investigated optimal control problems for fully coupled FBSDE driven by sub-diffusions, derived a corresponding stochastic maximum principle, and applied their results to control problems with state constraints. These results have laid important foundations for the theory of stochastic control under sub-diffusive dynamics and provided theoretical tools for further investigations of large-population stochastic control problems.

Based on the above studies, we investigate MFT for large-population systems driven by sub-diffusions. Within this framework, several theoretical challenges remain.
First, the filtration structure induced by sub-diffusions (see Section 2.1) implies that the adjoint process is adapted to a filtration larger than the one to which the admissible controls are adapted. Therefore, the optimality conditions need to be projected onto the respective information filtrations via conditional expectation to guarantee that the decentralized strategy satisfies individual information constraints and is implementable.
Second, solving large-population stochastic control problems relies on the well-posedness of the consistency condition system, whose core is a coupled mean-field FBSDE. For backward stochastic differential equations (BSDE) driven by sub-diffusions, the solution process $Z_t$ naturally belongs to a square-integrable space with respect to the random measure $dL_t$, rather than the classical square-integrable space with respect to $dt$ in the Brownian setting. When mean-field terms involving the expectation $\mathbb E[Z_t]$ are incorporated into the coupled FBSDE, the square integrability of $Z_t$ alone does not directly guarantee the square integrability of the corresponding mean-field term with respect to $dL_t$. This requires us to construct an appropriate solution space that accommodates the subdiffusive time structure and establish corresponding integrability estimates for the mean-field terms. These are key technical steps in proving the well-posedness of the mean-field FBSDE.
Finally, since the control variable enters both the drift and diffusion terms of the state equation, and the control cost involves the physical time scale as well as the random time scale induced by the inverse subordinator, the derivation of optimality conditions requires a joint treatment of the drift terms, stochastic integral terms, and control costs over distinct time scales within the large-population coupling framework. Therefore, the effective weight in the optimal control depends not only on the control cost measured on the physical time scale but also on that measured on the random time scale.

In this paper, we develop a framework for linear-quadratic mean-field teams driven by sub-diffusions and investigate the construction of decentralized strategies together with their asymptotic social optimality. The main contributions of this paper are summarized as follows:
\begin{itemize}
	\item \textbf{Variational analysis of the social cost and an auxiliary control formulation.} \\
	Starting from the social cost functional of the large-population system, we employ variational analysis and the person-by-person optimality principle to decompose the effects of an individual agent's control perturbation. Based on this decomposition, we formulate an auxiliary control problem and derive its optimality conditions by establishing a corresponding stochastic maximum principle. 
	\item \textbf{Well-posedness of mean-field FBSDE driven by sub-diffusions.}\\
	For a general class of mean-field FBSDE driven by sub-diffusions, we establish well-posedness under monotonicity and Lipschitz conditions, together with suitable smallness conditions on the coupling coefficients, by means of the discounting technique. We also establish existence and uniqueness results for the associated SDE and BSDE under monotonicity condition. These results provide the theoretical foundation for establishing the well-posedness of the consistency condition system.
	\item \textbf{Construction of decentralized strategies and asymptotic social optimality.}\\
	Based on the well-posedness of consistency condition system, we construct decentralized strategies that satisfy the individual information constraints. By estimating the errors between the finite-population system and the corresponding mean-field system, we prove the asymptotic social optimality of the proposed strategies. In particular, we obtain an $O(1/\sqrt{N})$ convergence rate for the normalized social cost gap, where $N$ denotes the number of agents.
\end{itemize}

The remainder of this paper is organized as follows. Section 2 introduces sub-diffusion processes and formulates the linear-quadratic MFT problem. In Section 3, we formulate an auxiliary control problem through variational analysis and derive the consistency condition system by means of the stochastic maximum principle. Section 4 investigates the well-posedness of general mean-field FBSDE driven by sub-diffusions and establishes the existence and uniqueness of solutions to the consistency condition system. In Section 5, we construct decentralized control strategies and prove their asymptotic social optimality.

\section{Problem Formulation}\label{formulation}

\subsection{Sub-diffusion Processes and Filtrations}
Let $\mathbb R^{n\times m}$ denote the Hilbert space of all real $n\times m$ matrices, equipped with the inner product
$
\langle A,B\rangle:=\operatorname{Tr}(AB^\top)
$
and the norm
$
\|A\|:=\langle A,A\rangle^{1/2}.
$
Denote by $\mathbb S^n$ the space of all real symmetric $n\times n$ matrices, and by $I_n$ the $n\times n$ identity matrix. Let $\mathbb S_+^n$ and $\widehat{\mathbb S}_+^n$ denote the sets of positive semidefinite and positive definite matrices in $\mathbb S^n$, respectively.
If $M(t)\in\widehat{\mathbb S}_+^n$ (respectively, $M(t)\in\mathbb S_+^n$) for all $t\in[0,T]$, we write $M(\cdot)>0$ (respectively, $M(\cdot)\geq0$). If there exists a constant $\delta>0$ such that $M(t)\geq\delta I_n$ for all $t\in[0,T]$, we write $M(\cdot)\gg0$.
For a Euclidean space $\mathbb H$, denote by $C([0,\infty);\mathbb H)$ the space of all continuous $\mathbb H$-valued functions on $[0,\infty)$. We also use $L^\infty(0,T;\mathbb H)$ to denote the space of all uniformly bounded $\mathbb{H}$-valued functions. 

Let $(\Omega,\mathcal F,P)$ be a complete probability space supporting $N$ independent standard real-valued Brownian motions $\{W_i(t),t\geq 0\}_{i=1}^N$ and $N$ independent subordinators $\{S_i(t),t\geq 0\}_{i=1}^N$, which are independent of the Brownian motions. Assume that each $S_i$ has drift coefficient $\kappa>0$ and Lévy measure $\nu$, and admits the decomposition $S_i(t)=\kappa t+S_i^0(t)$, where $S_i^0$ is a driftless subordinator with Lévy measure $\nu$. Let $L_i(t) := \inf\{r > 0 : S_i(r) > t\}$. For $i = 1, \dots, N$ and $t \ge 0$, define
$$
X_i(t) = X_0 + W_i\big(L_i\big((t - R_0)^+\big)\big), \quad \widetilde{R}_i(t) = R_0 + S_i\big(L_i\big((t - R_0)^+\big)\big) - t,
$$
with the initial value $(X_0,R_0)\in \mathbb R\times[0,\infty)$ and
$$
\widetilde{X}(t) := \big(X_1(t), \dots, X_N(t), \widetilde{R}_1(t), \dots, \widetilde{R}_N(t)\big).
$$
\begin{remark}
	The process $\widetilde{R}_i(t)$ is called the overshoot process. Since the inverse subordinator $L_i((t-R_0)^+)$ may remain constant over certain time intervals, the anomalous sub-diffusion $W_i(L_i((t-R_0)^+))$ also remains constant over these intervals. The overshoot process measures the remaining waiting time before the anomalous sub-diffusion resumes its evolution at physical time $t$.
	Although the anomalous sub-diffusion is not itself a Markov process, Theorem 3.1 of \cite{ZhangChen2023} shows that the augmented process $\widetilde{X}(t)$ is a time-homogeneous Markov process.
\end{remark}

For each $i=1,\dots,N$, we introduce the following filtrations.
\begin{enumerate}[label=(\arabic*)]
	\item \textbf{Natural filtrations of the driving processes.}\\
	Let $\{\mathcal G_t^{W_i}\}_{0\leq t\leq T}$ denote the natural augmented filtration generated by $W_i$, given by 
	$$\mathcal G_t^{W_i}:=\mathcal G_{t+}^{W_i,0}\vee\mathcal N_i,$$
	where $\mathcal G_t^{W_i,0}:=\sigma\{W_i(s); s\in[0,t]\}$, $\mathcal G_{t+}^{W_i,0}:=\bigcap_{s>t}\mathcal G_s^{W_i,0}$ and $\mathcal N_i:=\{A\in\mathcal G_\infty^{W_i,0}:\mathbb P(A)=0\}.$\\
	Similarly, let $\{\mathcal G_t^{L_i}\}_{0\leq t\leq T}$ denote the natural augmented filtration generated by the inverse subordinator $L_i$. 
	\item \textbf{Individual and population filtrations.}\\
	Let
	$$
	\mathbb F^i:=\{\mathcal F_t^{a,i}\}_{0\leq t\leq T},
	\quad
	\mathbb F:=\{\mathcal F_t^a\}_{0\leq t\leq T}
	$$
	denote the natural augmented filtrations generated by the individual process $X_i(\cdot)$ and the population process $(X_1(\cdot),\dots,X_N(\cdot))$, respectively, with $R_0=a$. 
	\item \textbf{Enlarged filtrations for the adjoint equations.}\\
	For a fixed constant $a\in[0,T)$, we first enlarge the Brownian filtration by incorporating the information generated by the inverse subordinator $L_i$ over the interval $[0,T-a]$, i.e.
	$$
	\widetilde{\mathcal G}_t^{W_i}
	:=\mathcal G_t^{W_i}\vee\mathcal G_{T-a}^{L_i},
	\quad t\geq0.
	$$
	Then we define the filtration
	$$
	\widetilde{\mathbb F}^{i}
	:=\{\widetilde{\mathcal F}_t^{a,i}\}_{0\leq t\leq T},
	\quad
	\widetilde{\mathcal F}_t^{a,i}
	:=\widetilde{\mathcal G}_{L_i((t-a)^+)}^{W_i}.
	$$
	Since $W_i$ and $L_i$ are independent, $W_i$ is an $\{\widetilde{\mathcal G}_t^{W_i}\}_{t\ge 0}$-martingale and so $W_i(L_i((t-a)^+))$ is a square-integrable $\widetilde{\mathbb F}^{i}$-martingale.
\end{enumerate}
\begin{remark}
	In the subsequent consistency condition system, we use $W(L((t-a)^+))$ to denote a generic sub-diffusion process. The corresponding filtrations $\mathbb H=\{\mathcal H_t^a\}_{0\leq t\leq T}$ and $\widetilde{\mathbb H}=\{\widetilde{\mathcal H}_t^a\}_{0\leq t\leq T}:=\{\widetilde{\mathcal G}_{L((t-a)^+)}^W\}_{0\leq t\leq T}$
	are defined analogously to $\mathbb F^i$ and $\widetilde{\mathbb F}^{,i}$, respectively.
\end{remark}

For $n\geq1$, we introduce the following spaces. Let
\begin{align*}
	&L_{\mathcal F}^2(\Omega;\mathbb R^n):=
	\left\{\xi:\Omega\to\mathbb R^n:\xi\text{ is }\mathcal F\text{-measurable},
	\ \mathbb E[|\xi|^2]<\infty\right\},\\
	&L_{\mathbb F}^2(0,T;\mathbb R^n):=
	\left\{x:[0,T]\times\Omega\to\mathbb R^n:x\text{ is }\mathbb F\text{-progressively measurable},\ \mathbb E\left[\int_0^T|x(t)|^2\,dt\right]<\infty\right\}.
\end{align*}

The following lemma establishes the absolute continuity of the random measure induced by $L_i((t-a)^+)$ with respect to the Lebesgue measure. This property will be used in the subsequent analysis.
\begin{lemma}[\protect{\cite[Proposition 3.2]{ZhangChen2023}}]\label{measure}
	Suppose $S_i = \{S_i(t); t \ge 0\}$ is a subordinator with drift $\kappa > 0$ starting from $0$. Then for any $R_0=a \ge 0$ and $t \ge 0$,
	\begin{equation*}
		\d L_i\big((t-a)^+\big) = \kappa^{-1}\mathbf{1}_{\{\widetilde{R}_i^a(t)=0\}}\d t.
	\end{equation*}
\end{lemma}

\subsection{The linear-quadratic Mean-field Team Problem}

We consider a weakly coupled large-population system consisting of $N$ agents, denoted by $\{\mathcal A_i:1\leq i\leq N\}$. The dynamics of the agents are described by the following system of linear stochastic differential equations driven by sub-diffusions:
\begin{equation}\label{state equation}
	\left\{
	\begin{aligned}
		\d x_i(t)=&\Big[A(t)x_i(t)+B(t)u_i(t)+F(t)x^{(N)}(t)\Big]\d t
		+D(t)u_i(t)\d W_i\big(L_i((t-a)^+)\big),\\
		x_i(0)=&x_0\in\mathbb R^n,\qquad 1\leq i\leq N,
	\end{aligned}
	\right.
\end{equation}
where $x^{(N)}(t):=\frac{1}{N}\sum_{i=1}^N x_i(t)$ denotes the empirical state average of the population, which characterizes the mean-field interaction among the agents. Throughout the paper, the coefficient functions $A(\cdot)$, $B(\cdot)$, $D(\cdot)$, and $F(\cdot)$ may depend on time. For notational simplicity, we shall occasionally suppress the time variable $t$ whenever no confusion arises.

Let $u(\cdot)=(u_1(\cdot),\dots,u_N(\cdot))$ denote the strategy profile of all $N$ agents. For each $i=1,\dots,N$, let
$
u_{-i}(\cdot):=(u_1(\cdot),\dots,u_{i-1}(\cdot),u_{i+1}(\cdot),\dots,u_N(\cdot))
$
denote the strategy profile of all agents except the $i$-th agent.
For $a\in[0,T)$ and $i=1,\dots,N$, the set of admissible centralized strategies for agent $\mathcal A_i$ is defined by
\begin{align*}
	\mathcal U_a^{i,c}:=\left\{u_i(\cdot):[0,T]\times\Omega\to\mathbb R^m\ \middle|\ u_i(\cdot)\text{ is }\mathbb F\text{-progressively measurable},\ \mathbb E\int_0^T|u_i(t)|^2\,\mathrm dt<\infty \right\}.
\end{align*}
Similarly, the set of admissible decentralized strategies for agent $\mathcal A_i$ is defined by
\begin{align*}
	\mathcal U_a^{i,d}:=\left\{u_i(\cdot):[0,T]\times\Omega\to\mathbb R^m\ \middle|\ u_i(\cdot)\text{ is }\mathbb F^i\text{-progressively measurable},\ \mathbb E\int_0^T|u_i(t)|^2\,\mathrm dt<\infty \right\}.
\end{align*}

For each agent $\mathcal A_i$, $i=1,\dots,N$, the cost functional is defined by
\begin{equation}\label{cost}
	\begin{aligned}
		&\mathcal{J}_i\big(u_i(\cdot); u_{-i}(\cdot)\big) \\
		= & \frac{1}{2}\mathbb{E}\Bigg\{
		\int_0^T \bigg[
		\Big\langle Q(t)\big(x_i(t) - H(t)x^{(N)}(t)\big), x_i(t) - H(t)x^{(N)}(t)\Big\rangle + \Big\langle R_1(t)u_i(t), u_i(t)\Big\rangle
		\bigg] dt\\
		&\quad +\int_0^T\Big\langle R_2(t)u_i(t), u_i(t)\Big\rangle\d L_i\big((t - a)^+\big) + \Big\langle G\big(x_i(T) - \Gamma x^{(N)}(T)\big), x_i(T) - \Gamma x^{(N)}(T)\Big\rangle
		\Bigg\}.
	\end{aligned}
\end{equation}
The social cost functional of the population is defined as the sum of the individual cost functionals:
\begin{equation*}
	\mathcal J_{\mathrm{soc}}^{(N)}(u(\cdot))
	:=\sum_{i=1}^N\mathcal J_i\big(u_i(\cdot);u_{-i}(\cdot)\big).
\end{equation*}

We impose the following assumptions on the coefficient functions and matrices:
\begin{description}
	\item[(H1)] $A(\cdot),F(\cdot)\in L^\infty(0,T;\mathbb R^{n\times n})$ and $B(\cdot),D(\cdot)\in L^\infty(0,T;\mathbb R^{n\times m})$.
	
	\item[(H2)] $Q(\cdot),H(\cdot)\in L^\infty(0,T;\mathbb S_+^n)$, $R_1(\cdot),R_2(\cdot)\in L^\infty(0,T;\widehat{\mathbb S}_+^m)$, $G,\Gamma\in\mathbb S_+^n$, and $R_1(\cdot),R_2(\cdot)\gg0$.
\end{description}

Under assumption (H1), for any admissible centralized strategy profile $u(\cdot)=(u_1(\cdot),\dots,u_N(\cdot))$, with $u_i(\cdot)\in\mathcal U_a^{i,c}$, $i=1,\dots,N$, the state equation \eqref{state equation} admits a unique strong solution $x(\cdot)=(x_1(\cdot),\dots,x_N(\cdot))\in L_{\mathbb F}^2(0,T;\mathbb R^{Nn})$ (see \cite{ZhangChen2023}). Consequently, under assumption (H2), the cost functional \eqref{cost} is well-defined.
We can now formulate the following centralized optimization problem.
\begin{problem}\label{centralized problem}
	Find an admissible centralized strategy profile
	$\bar u(\cdot)=(\bar u_1(\cdot),\dots,\bar u_N(\cdot))$, with
	$\bar u_i(\cdot)\in\mathcal U_a^{i,c}$, $i=1,\dots,N$, such that
	\begin{equation*}
		\mathcal J_{\mathrm{soc}}^{(N)}(\bar u(\cdot))
		=
		\inf_{u(\cdot)\in\prod_{i=1}^N\mathcal U_a^{i,c}}
		\mathcal J_{\mathrm{soc}}^{(N)}(u(\cdot)).
	\end{equation*}
\end{problem}

Although the centralized optimization problem provides a benchmark for the minimum social cost, its implementation requires each agent to have access to the information of the entire population. This is generally impractical in large-population systems. Instead, decentralized strategies based on local information provide a more efficient and feasible approach. Although decentralized strategies may not achieve the centralized optimal social cost for a finite population, it is desirable to construct decentralized strategies whose corresponding social costs asymptotically approach the centralized optimal social cost as the population size tends to infinity. This leads to the following definition of $\varepsilon$-social optimal.
\begin{definition}
	A decentralized strategy profile $\tilde u(\cdot)=\{\tilde u_i(\cdot)\in\mathcal U_a^{i,d}\}_{i=1}^N$ is said to be $\varepsilon$-social optimal if there exists a sequence $\varepsilon(N)>0$, satisfying
	$$
	\lim_{N\to+\infty}\varepsilon(N)=0,
	$$
	such that
	$$
	\frac{1}{N}\Big(\mathcal J^{(N)}_{\mathrm{soc}}
	(\tilde u(\cdot))-\inf_{u(\cdot)\in\prod_{i=1}^N\mathcal U_a^{i,d}}\mathcal J^{(N)}_{\mathrm{soc}}(u(\cdot))\Big)\leq\varepsilon(N).
	$$
\end{definition}

\section{Variational Decomposition and Auxiliary Control Problem}

\subsection{Variational Analysis of the Social Cost}\label{Variational decomposition}

Under the convexity assumptions imposed above, the centralized optimization problem admits an optimal strategy profile, denoted by $\bar u=(\bar u_1,\ldots,\bar u_N)$. The corresponding optimal states of the $N$ agents are denoted by $\bar x=(\bar x_1,\ldots,\bar x_N)$.
Despite the existence of the centralized optimal solution, solving the centralized optimization problem becomes computationally intractable as the population size $N$ increases, due to the curse of dimensionality. Moreover, as discussed above, it is also challenging for each agent to obtain information about the entire population. 
To overcome this difficulty, we adopt a variational decomposition approach based on the person-by-person optimality principle to construct a decentralized auxiliary control problem, in which each agent determines its optimal control based solely on locally available information.

First, we perturb the strategy of agent $\mathcal A_i$ by replacing its optimal control $\bar u_i$ with an alternative admissible control $u_i$, while keeping the strategies of all other agents fixed at $\bar u_{-i}$. Let $\delta u_i:=u_i-\bar u_i$ denote the control perturbation. This perturbation directly affects the state of agent $\mathcal A_i$, resulting in a direct state variation $\delta x_i$. Furthermore, due to the coupling among agents through the empirical state average $x^{(N)}$, the perturbation also induces indirect state variations $\delta x_{j,i}$ in the states of the other agents $\mathcal A_j$, $j\neq i$. Here, the additional subscript $i$ indicates that the variation $\delta x_{j,i}$ in the state of agent $\mathcal A_j$ is induced by the perturbation $\delta u_i$ in the control of agent $\mathcal A_i$.
By subtracting the state equations \eqref{state equation} under the original optimal strategy profile $\bar u$ from those under the perturbed strategy profile $(u_i, \bar u_{-i})$, we obtain that the state variations $\delta x_i$ and $\delta x_{j,i}$ satisfy the following equations.
\begin{equation*}
	\left\{\begin{aligned}
		\d\delta x_i(t)&=\Big[A(t)\delta x_i(t)+B(t)\delta u_i(t)+F(t)\delta x^{(N)}(t)\Big]\d t+D(t)\delta u_i(t)\d W_i\big(L_i\big((t - a)^+\big)\big),\\
		\d\delta x_{j,i}(t)&=\Big[A(t)\delta x_{j,i}(t)+F(t)\delta x^{(N)}(t)\Big]\d t,\\ 
		\delta x_i(0)&=0,\quad \delta x_{j,i}(0)=0, \  j \neq i.
	\end{aligned}\right.
\end{equation*}
where $\delta x^{(N)}(t)=\frac{1}{N}\big(\delta x_i(t)+\sum_{j\neq i}\delta x_{j,i}(t)\big)$. We define
$
\delta x_{-i}(t):=\sum_{j\neq i}\delta x_{j,i}(t)
$
as the aggregate state variation induced in all agents other than $\mathcal A_i$ by the perturbation $\delta u_i$. By summing the state variation equations over all $j\neq i$, we obtain the following equation for the aggregate state variation:
\begin{equation*}
	\left\{\begin{aligned}
		\d\delta x_{-i}(t)&=\Big[A(t)\delta x_{-i}(t)+(N-1)F(t)\delta x^{(N)}(t)\Big]\d t,\\
		\delta x_{-i}(0)&=0.
	\end{aligned}\right.
\end{equation*}
Next, we examine the difference between the cost functionals $\mathcal{J}_i\big(u_i(\cdot); \bar u_{-i}(\cdot)\big)$ and $\mathcal{J}_i\big(\bar u_i(\cdot); \bar u_{-i}(\cdot)\big)$. In particular, we focus on the first variation of the principal cost functional, which is given by
\begin{equation*}\label{variation-cost function-i}
	\begin{aligned}
		&\delta \mathcal J_{i}(\delta u_i)\\
		=&\mathbb E\Bigg\{\int_0^T\bigg[\Big\langle Q(t)\big(\bar x_i(t)- H(t)\bar x^{(N)}(t)\big),\delta x_i(t)- H(t)\delta x^{(N)}(t)\Big\rangle+\Big\langle R_1(t)\bar u_i(t),\delta u_i(t)\Big\rangle\bigg] \d t\\
		&\quad+\int_0^T\Big\langle R_2(t)\bar u_i(t),\delta u_i(t)\Big\rangle \d L_i\big((t - a)^+\big) +\Big\langle G\big(\bar x_i(T)-\Gamma\bar x^{(N)}(T)\big),\delta x_i(T)-\Gamma\delta x^{(N)}(T)\Big\rangle\Bigg\}.
	\end{aligned}
\end{equation*}	
Similarly, the first variations of the marginal cost functionals are given by
\begin{equation*}\label{variation-cost function-j}
	\begin{aligned}
		\delta \mathcal J_{j,i}(\delta u_i)=&\mathbb E\Bigg\{\int_0^T\Big\langle Q(t)\big(\bar x_j(t)- H(t)\bar x^{(N)}(t)\big),\delta x_{j,i}(t)- H(t)\delta x^{(N)}(t)\Big\rangle \d t\\
		&\quad+\Big\langle G\big(\bar x_j(T)-\Gamma\bar x^{(N)}(T)\big),\delta x_{j,i}(T)-\Gamma\delta x^{(N)}(T)\Big\rangle\Bigg\},\quad j\neq i.
	\end{aligned}
\end{equation*}
Therefore, by aggregating the first variations of the cost functionals induced by the control perturbation of agent $\mathcal A_i$, we obtain the following first variation of the social cost functional:
\begin{align*}
	&\delta \mathcal J_{soc}^{(N)}(\delta u_i)\\
	=&\mathbb E\Bigg\{\int_0^T\bigg[\Big\langle Q\big(\bar x_i- H\bar x^{(N)}\big),\delta x_i- H\delta x^{(N)}\Big\rangle+\sum_{j\neq i}\Big\langle Q\big(\bar x_j- H\bar x^{(N)}\big),\delta x_{j,i}- H\delta x^{(N)}\Big\rangle+\big\langle R_1\bar u_i,\delta u_i\big\rangle \bigg]\d t\\
	&\quad+\int_0^T\big\langle R_2\bar u_i,\delta u_i\big\rangle\d L_i\big((t - a)^+\big)+\Big\langle G\big(\bar x_i(T)-\Gamma\bar x^{(N)}(T)\big),\delta x_i(T)-\Gamma\delta x^{(N)}(T)\Big\rangle\\
	&\quad+\sum_{j\neq i}^N\Big\langle G\big(\bar x_j(T)-\Gamma\bar x^{(N)}(T)\big),\delta x_{j,i}(T)-\Gamma\delta x^{(N)}(T)\Big\rangle\Bigg\}\\
	=&\mathbb E\Bigg\{\int_0^T\bigg[\big\langle Q\bar x_i,\delta x_i\big\rangle+\sum_{j\neq i}\big\langle Q\bar x_j,\delta x_{j,i}\big\rangle+\big\langle\mathcal H(H,Q)\bar x^{(N)}, \delta x_i\big\rangle+\big\langle\mathcal H(H,Q)\bar x^{(N)}, \delta x_{-i}\big\rangle+\big\langle R_1\bar u_i,\delta u_i\big\rangle \bigg]\d t\\
	&\quad+\int_0^T\big\langle R_2\bar u_i,\delta u_i\big\rangle\d L_i\big((t - a)^+\big)+\big\langle G\bar x_i(T),\delta x_i(T)\big\rangle+\sum_{j\neq i}\big\langle G\bar x_j(T),\delta x_{j,i}(T)\big\rangle\\
	&\quad+\big\langle \mathcal H(\Gamma,G)\bar x^{(N)}(T), \delta x_i(T)\big\rangle+\big\langle \mathcal H(\Gamma,G)\bar x^{(N)}(T), \delta x_{-i}(T)\big\rangle\Bigg\},
\end{align*}
where $\mathcal H(\alpha,\beta):=-\beta\alpha-\alpha^\top\beta+\alpha^\top\beta\alpha$. 
First, based on heuristic arguments, we approximate the empirical state average $\bar{x}^{(N)}$ by its mean-field limit $\hat{x}$.
\begin{align}\label{cost variation-social cost-hatx}
	&\delta \mathcal J_{soc}^{(N)}(\delta u_i)\nonumber\\
	=&\mathbb E\bigg\{\int_0^T\bigg[\big\langle Q\bar x_i,\delta x_i\big\rangle+\sum_{j\neq i}\big\langle Q\bar x_j,\delta x_{j,i}\big\rangle+\big\langle\mathcal H(H,Q)\hat x, \delta x_i\big\rangle+\big\langle\mathcal H(H,Q)\hat x, \delta x_{-i}\big\rangle+\big\langle R_1\bar u_i,\delta u_i\big\rangle \bigg]\d t\nonumber\\
	&\quad+\int_0^T\big\langle R_2\bar u_i,\delta u_i\big\rangle\d L_i\big((t - a)^+\big)+\big\langle G\bar x_i(T),\delta x_i(T)\big\rangle+\sum_{j\neq i}\big\langle G\bar x_j(T),\delta x_{j,i}(T)\big\rangle\nonumber\\
	&\quad+\big\langle \mathcal H(\Gamma,G)\hat x(T), \delta x_i(T)\big\rangle+\big\langle \mathcal H(\Gamma,G)\hat x(T), \delta x_{-i}(T)\big\rangle\bigg\}+\varepsilon_1,
\end{align}
where 
\begin{align*}
	\varepsilon_1=\mathbb E\int_0^T\Big\langle \mathcal H(H,Q)\big(\bar x^{(N)}-\hat x\big),N\delta x^{(N)}\Big\rangle \d t + \mathbb E \Big\langle\mathcal H(\Gamma,G)\big(\bar x^{(N)}(T)-\hat x(T)\big),N\delta x^{(N)}(T)\Big\rangle.
\end{align*}
Unlike mean-field games,  in mean-field teams fixing the state average at its mean-field limit is not sufficient to construct an auxiliary control problem that depends only on local information. This is because a perturbation of the control of agent $\mathcal A_i$ induces marginal state variations in all the other agents, whose aggregate contribution to the variation of the social cost functional cannot be neglected. 
Therefore, these marginal state variations must be further accounted for to construct a decentralized auxiliary control problem.
Next, we introduce the limiting processes $x_j^*$ and $x^{**}$ to approximate $N\delta x_{j,i}$ and $\delta x_{-i}$, respectively. These processes are characterized by the following coupled equations.
\begin{equation*}
	\left\{\begin{aligned}
		&\d x_j^*(t)=\Big[A(t)x_j^*(t)+F(t)\delta x_i(t)+F(t)x^{**}(t)\Big]\d t,\quad x_j^*(0)=0,\quad j\neq i\\
		&\d x^{**}(t)=\Big[ \big(A(t)+F(t)\big) x^{**}(t)+F(t)\delta x_i(t)\Big]\d t,\quad x^{**}(0)=0.
	\end{aligned}\right.
\end{equation*}
Therefore,
\begin{align}\label{cost variation-social cost-xstar}
	&\delta \mathcal J_{soc}^{(N)}(\delta u_{i})\nonumber\\
	=&\mathbb E\bigg\{\int_0^T\bigg[\big\langle Q\bar x_i,\delta x_i\big\rangle+\frac{1}{N}\sum_{j\neq i}\big\langle Q\bar x_j,x_j^*\big\rangle+\big\langle\mathcal H(H,Q)\hat x, \delta x_i\big\rangle+\big\langle\mathcal H(H,Q)\hat x, x^{**}\big\rangle+\big\langle R_1\bar u_i,\delta u_i\big\rangle \bigg]\d t\nonumber\\
	&\quad+\int_0^T\big\langle R_2\bar u_i,\delta u_i\big\rangle\d L_i\big((t - a)^+\big)+\big\langle G\bar x_i(T),\delta x_i(T)\big\rangle+\frac{1}{N}\sum_{j\neq i}\big\langle G\bar x_j(T),x_j^*(T)\big\rangle\nonumber\\
	&\quad+\big\langle \mathcal H(\Gamma,G)\hat x(T), \delta x_i(T)\big\rangle+\big\langle \mathcal H(\Gamma,G)\hat x(T), x^{**}(T)\big\rangle\bigg\}+\sum_{l=1}^{3}\varepsilon_l,	
\end{align}
where
\begin{equation*}\left\{\begin{aligned}
		&\varepsilon_2= \mathbb E\int_0^T\frac{1}{N}\sum_{j\neq i}\Big\langle Q\bar x_j, N\delta x_{j,i}-x^*_j\Big\rangle \d t + \frac{1}{N}\sum_{j\neq i}\mathbb E\Big\langle G\bar x_j(T),N\delta x_{j,i}(T)-x^*_j(T)\Big\rangle,\\
		&\varepsilon_3= \mathbb{E}\int_0^T\Big\langle \mathcal H(H,Q)\hat x,\delta x_{-i}-x^{**}\Big\rangle \d t + \mathbb{E}\Big\langle \mathcal H(\Gamma,G)\hat x(T),\delta x_{-i}(T)-x^{**}(T)\Big\rangle.
	\end{aligned}\right.\end{equation*}
Observe that although the process $x_j^*$ carries the subscript $j$, it is in fact identical for all $j\neq i$, $1\leq j\leq N$. Thus, the subscript $j$ can be omitted without ambiguity. 
Next, following the classical approach, we introduce the following adjoint equations, denoted by $\{y_1^j:1\leq j\leq N,\ j\neq i\}$ and $y_2$, in order to eliminate the terms involving $x_j^*$ and $x^{**}$ from \eqref{cost variation-social cost-xstar}.
\begin{equation}\label{explicit adjoint}\left\{\begin{aligned}
		&\d y_1^j=-\Big[Q\bar x_j+A^\top y_1^j\Big] \d t+z_{1}^{jj}\d W_j\big(L_j\big((t - a)^+\big)\big)+\sum_{k=1,k\neq j}^Nz_{1}^{jk}\d W_k\big(L_k\big((t - a)^+\big)\big),\\
		&\d y_2=-\Big[A^\top y_2 +F^\top y_2+F^\top \mathbb Ey_1^j +\mathcal H(H,Q)\hat x\Big]\d t,\\
		&y_1^j(T)= G\bar x_j(T),\ j\neq i,\ y_2(T)=\mathcal H(\Gamma,G)\hat x(T).
	\end{aligned}\right.\end{equation}
In the adjoint equation \eqref{explicit adjoint}, $y_1^j$ depends on $\bar{x}_j$. Given the solvability of $\bar{x}_j$, the existence and uniqueness of the solution $y_1^j$ follow from classical results. Note that $y_2$ is coupled with $y_1^j$ through $\mathbb E[y_1^j]$, rather than through the sample paths of $y_1^j$. Therefore, we can focus solely on determining $\mathbb E[y_1^j]$ and $y_2$, thereby avoiding the computational difficulties associated with solving for the processes $\{y_1^j:1\leq j\leq N,\ j\neq i\}$. We will determine $\mathbb E[y_1^j]$ and $y_2$ through the consistency condition system developed in Section \ref{auxiliary problem}.
Clearly, the processes $\{y_1^j:1\leq j\leq N,\ j\neq i\}$ are identically distributed. We therefore introduce the notation
$
\hat y_1(t):=\mathbb E[y_1^j(t)], j\neq i.
$
Applying Itô's formula to $\langle y_1^j,x_j^*\rangle$, summing over $j=1,\ldots,N$, $j\neq i$, dividing both sides by $N$, and then taking expectations, we obtain
\begin{equation}\label{Ito formula-1}\begin{aligned}
		\frac{1}{N}\sum_{j\neq i}\mathbb E\big\langle G\bar x_j(T),x_j^*(T)\big\rangle=&\mathbb E\int_0^T\frac{1}{N}\sum_{j\neq i}\Big[-\big\langle Q\bar x_j,x_j^*\big\rangle+\big\langle y_1^j,F\delta x_i+Fx^{**}\big\rangle\Big]\d t.
\end{aligned}\end{equation}
Similarly, 
\begin{equation}\label{Ito formula-2}\begin{aligned}
		\mathbb E\big\langle \mathcal H(\Gamma,G)\hat x(T), x^{**}(T)\big\rangle=&\mathbb E\int_0^T\Big[-\big\langle\mathcal H(H,Q)\hat x+F^\top\mathbb E y_1^j,x^{**}\big\rangle +\big\langle y_2,F \delta x_i\big\rangle \Big]\d t.
\end{aligned}\end{equation}
Combing \eqref{Ito formula-1} and \eqref{Ito formula-2} with \eqref{cost variation-social cost-xstar}, we have
\begin{equation}\label{cost variation-social cost-y12}
	\begin{aligned}
		&\delta \mathcal J_{soc}^{(N)}(\delta u_{i})\\
		=&\mathbb E\bigg\{\int_0^T\bigg[\big\langle Q\bar x_i,\delta x_i\big\rangle+\big\langle F^\top \hat y_1+F^\top y_2+\mathcal H(H,Q)\hat x, \delta x_i\big\rangle+\big\langle R_1\bar u_i,\delta u_i\big\rangle \bigg]\d t\\
		&\quad+\int_0^T\big\langle R_2\bar u_i,\delta u_i\big\rangle\d L_i\big((t - a)^+\big)+\big\langle G\bar x_i(T),\delta x_i(T)\big\rangle+\big\langle \mathcal H(\Gamma,G)\hat x(T), \delta x_i(T)\big\rangle\bigg\}+\sum_{l=1}^{5}\varepsilon_l,
	\end{aligned}
\end{equation}
where
\begin{equation*}\left\{\begin{aligned}
		&{\varepsilon}_{4}=\mathbb E\int_0^T\Big\langle F^\top\Big(\frac{1}{N}\sum_{j\neq i}y_1^j-\hat y_1\Big),x^{**}\Big\rangle \d t,\\
		&{\varepsilon}_{5}=\mathbb E\int_0^T\Big\langle F^\top\Big(\frac{1}{N}\sum_{j\neq i}y_1^j-\hat y_1\Big),\delta x_i\Big\rangle \d t.
	\end{aligned}\right.\end{equation*}
Since the terms $\varepsilon_l, l=1,\ldots,5$, are asymptotically negligible (as will be rigorously established in Section \ref{Asymptotic optimality}), and \eqref{cost variation-social cost-y12} depends directly only on the principal variation, we can construct a limiting auxiliary control problem for agent $\mathcal A_i$. We conclude this section by formulating the corresponding decentralized auxiliary cost variation $\delta J_i(\delta u_i)$.
\begin{equation}\label{cost variation-auxiliary cost}\begin{aligned}
		&\delta J_i(\delta u_{i})\\
		=&\mathbb E\bigg\{\int_0^T\bigg[\big\langle Q\bar x_i,\delta x_i\big\rangle+\big\langle F^\top \hat y_1+F^\top y_2+\mathcal H(H,Q)\hat x, \delta x_i\big\rangle+\big\langle R_1\bar u_i,\delta u_i\big\rangle \bigg]\d t\\
		&\quad+\int_0^T\big\langle R_2\bar u_i,\delta u_i\big\rangle\d L_i\big((t - a)^+\big)+\big\langle G\bar x_i(T),\delta x_i(T)\big\rangle+\big\langle \mathcal H(\Gamma,G)\hat x(T), \delta x_i(T)\big\rangle\bigg\}.
\end{aligned}\end{equation}
\begin{remark}
	It should be noted that the terms appearing in \eqref{cost variation-social cost-y12} and \eqref{cost variation-auxiliary cost}, such as $\bar{x}_i$, are not identical. The state equation associated with the auxiliary control problem will be presented in the next section. In particular, the control $\bar{u}_i$ in \eqref{cost variation-auxiliary cost} belongs to the decentralized admissible strategy set $\mathcal U_a^{i,d}$. Moreover, the error term introduced in passing from \eqref{cost variation-social cost-y12} to \eqref{cost variation-auxiliary cost} is also asymptotically negligible, as will be rigorously established in Section \ref{Asymptotic optimality}.
\end{remark}

\subsection{Auxiliary Control Problem and consistency condition system}\label{auxiliary problem}
Based on the variational decomposition developed in the previous section, we formulate the following auxiliary control (AC) problem for a generic agent $\mathcal A_i$. The state process $x_i(\cdot)$ satisfies
\begin{align*}
	\left\{
	\begin{aligned}
		dx_i(t)&=\big[A(t)x_i(t)+B(t)u_i(t)+F(t)\hat x(t)\big]\d t + D(t)u_i(t)\d W_i\big(L_i((t-a)^+)\big),\\
		x_i(0)&=x_0.
	\end{aligned}
	\right.
\end{align*}
The cost functional associated with agent $\mathcal A_i$ is
\begin{align*}
	\begin{aligned}
		J_i(u_i(\cdot))
		=\frac12\mathbb E\bigg\{&\int_0^T\Big[\langle Q(t)x_i(t),x_i(t)\rangle
		+2\langle\Xi(t),x_i(t)\rangle+\langle R_1(t)u_i(t),u_i(t)\rangle\Big]\d t\\
		&+\int_0^T\langle R_2(t)u_i(t),u_i(t)\rangle\d L_i((t-a)^+)+\langle Gx_i(T),x_i(T)\rangle+2\langle\Lambda,x_i(T)\rangle\bigg\},
	\end{aligned}
\end{align*}
where
\begin{equation}\begin{aligned}\label{undetermined}
		&\Lambda=\mathcal H(\Gamma,G)\hat x(T),\quad \Xi=F^\top \hat y_1+F^\top y_2+\mathcal H(H,Q)\hat x.
\end{aligned}\end{equation}

\begin{problem}[Auxiliary control problem]
	Find an admissible control $\bar u_i(\cdot) \in \mathcal U_a^{i,d}$ such that
	\begin{equation*}
		J_i(\bar u_i(\cdot))=\inf_{u_i(\cdot) \in \mathcal U_a^{i,d}}J_i( u_i(\cdot)).
	\end{equation*}
\end{problem}

We apply the stochastic maximum principle to the linear-quadratic Problem (AC). We first establish a stochastic maximum principle for control problems with convex control domains.
\begin{proposition}[stochastic maximum principle]\label{smp}
	Suppose that (H1) and (H2) hold. Let $u_i^*(\cdot)\in $ be a local optimal control of Problem (AC) with $a\geq 0$, and let $x_i^*(\cdot)$ be the corresponding state process. Then for almost every $t\in[0,T]$, almost surely
	$$
	\left(R_1(t)+\kappa^{-1}R_2(t)\mathbf{1}_{\{\widetilde{R}_i^a(t)=0\}}\right)u_i^*(t)-B^\top(t)\mathbb{E}\big[p_i^*(t)|\mathcal{F}_t^{a,i}\big]-\kappa^{-1}D^\top(t) \mathbb{E}\big[q_i^*(t)|\mathcal{F}_t^{a,i}\big]\mathbf{1}_{\{\widetilde{R}_i^a(t)=0\}}=0,
	$$
	where $(p_i^*(\cdot), q_i^*(\cdot))$ is a $\{\widetilde{\mathcal{F}}_t^{a,i};t\in[0,T]\}$-progressively measurable process solving the following adjoint equation with the optimal state $x_i^*(\cdot)$:
	\begin{equation}\nonumber\left\{\begin{aligned}
			&\d p_i^*(t)=-\Big[A(t)^\top p_i^*(t)-Q(t)x_i^*(t)-\Xi(t)\Big]\d t+q_i^*(t)\d W_{i}\big(L_i\big((t - a)^+\big)\big),\\
			&p_i^*(T)=-Gx_i^*(T)-\Lambda.
		\end{aligned}\right.\end{equation}
\end{proposition}

\proof The proof follows an argument similar to that used in Theorem 5.17 in \cite{ZhangChen2023, ZCerrata}, with the only modification being the incorporation of an additional integral with respect to $\d L_i\big((t-a)^+\big)$ into the cost functional. We omit the details here. \qed

Let $\widehat R(t) = R_1(t)+\kappa^{-1}R_2(t)\mathbf{1}_{\{\widetilde{R}_i^a(t)=0\}}$.
Since the cost functional of Problem (AC) is strictly convex and coercive, there exists a unique optimal control $u_i^*(\cdot)\in\mathcal U_a^{i,d}$ satisfying
\begin{align*}
	J_i(u_i^*(\cdot))=\inf_{u_i\in\mathcal U_a^{i,d}}J_i(u_i(\cdot)).
\end{align*}
Therefore, by Proposition \ref{smp}, the optimal control is given by
\begin{align}\label{optimal control}
	u_i^*(t)=\widehat R(t)^{-1}\Big[B(t)^\top \mathbb{E}\big[p_i^*(t)|\mathcal{F}_t^{a,i}\big]+\kappa^{-1}D(t)^\top \mathbb{E}\big[q_i^*(t)|\mathcal{F}_t^{a,i}\big]\mathbf{1}_{\{\widetilde{R}_i^a(t)=0\}}\Big].
\end{align}
The corresponding Hamiltonian system for Problem (AC) is given by
\begin{equation}\label{Hamiltonian system}\left\{\begin{aligned}
		&\d x_i^*=\Big[Ax_i^*+B\widehat R^{-1}B^\top\mathbb{E}\big[p_i^*|\mathcal{F}_t^{a,i}\big]+F\hat x\Big]\d t+B\widehat R^{-1}D^\top\mathbb{E}\big[q_i^*|\mathcal{F}_t^{a,i}\big]\d L_i\big((t - a)^+\big)\\
		&\qquad\quad+D\widehat R^{-1}\Big[B^\top\mathbb{E}\big[p_i^*|\mathcal{F}_t^{a,i}\big]+\kappa^{-1}D^\top\mathbb{E}\big[q_i^*|\mathcal{F}_t^{a,i}\big]\mathbf{1}_{\{\widetilde{R}_i^a(t)=0\}}\Big]\d W_{i}\big(L_i\big((t - a)^+\big)\big),\\
		&\d p_i^*=-\Big[A^\top p_i^*-Qx_i^*-\Xi\Big]\d t+q_i^*\d W_{i}\big(L_i\big((t - a)^+\big)\big),\\
		&x_i^*(T)=x_0,\ p_i^*(T)=-Gx_i^*(T)-\Lambda.
	\end{aligned}\right.\end{equation}

Next, we address the undetermined terms in the Hamiltonian system. By the consistency condition, we have
\begin{align*}
	\hat{x}(t)
	=\lim_{N\to\infty}\frac{1}{N}\sum_{i=1}^N x_i^*(t)
	=\mathbb{E}[x_i^*(t)],
\end{align*}
where the second equality follows from the law of large numbers.
To determine $(\hat y_1,y_2)$, which are introduced through the adjoint equations \eqref{explicit adjoint}, we establish the following coupled system in the limit as $N\to\infty$, where $\hat y_1=\mathbb E[y_1]$:
\begin{equation*}\left\{\begin{aligned}
		&\d y_1=-\Big[Qx^*_i+A^\top y_1\Big] \d t+z_1\d W_i\big(L_i\big((t - a)^+\big)\big),\\
		&\d y_2=-\Big[A^\top y_2 +F^\top y_2+F^\top \hat y_1 +\mathcal H(H,Q)\hat x\Big]\d t,\\
		&y_1(T)= Gx^*_i(T), \ y_2(T)=\mathcal H(\Gamma,G)\hat x(T).
	\end{aligned}\right.\end{equation*}
Therefore, for the generic agent, we obtain the following consistency condition system.
\begin{equation}\label{consistency condition system}\left\{\begin{aligned}
		&\d\alpha=\Big[A\alpha+B\widehat R^{-1}B^\top\mathbb{E}\big[\beta|\mathcal{H}_t^{a}\big]+F\mathbb{E}\alpha\Big]\d t
		+B\widehat R^{-1}D^\top\mathbb{E}\big[\gamma|\mathcal{H}_t^{a}\big]\d L\big((t - a)^+\big)\\ 
		&\qquad\quad+D\widehat R^{-1}\Big[B^\top\mathbb{E}\big[\beta|\mathcal{H}_t^{a}\big]+\kappa^{-1}D^\top\mathbb{E}\big[\gamma|\mathcal{H}_t^{a}\big]\mathbf{1}_{\{\widetilde{R}^a(t)=0\}}\Big]\d W\big(L\big((t - a)^+\big)\big),\\
		&\d\beta=-\Big[A^\top\beta-Q\alpha-F^\top \mathbb{E} \zeta-F^\top \xi-\mathcal H(H,Q)\mathbb{E}\alpha\Big]\d t+\gamma \d W\big(L\big((t - a)^+\big)\big),\\
		&d\zeta=-\Big[A^\top \zeta+Q \alpha\Big] \d t+\eta \d W\big(L\big((t - a)^+\big)\big),\\
		&\d\xi=-\Big[A^\top\xi+F^\top\xi+F^\top\mathbb E\zeta+\mathcal H(H,Q)\mathbb{E}\alpha\Big]\d t,\\
		&\alpha(0)=x_0,\ \beta(T)=-G\alpha(T)-\mathcal H(\Gamma,G)\mathbb{E}\alpha(T),\ \zeta(T)=G\alpha(T),\ \xi(T)=\mathcal H(\Gamma,G)\mathbb{E}\alpha(T).
	\end{aligned}\right.\end{equation}
Here, $W\big(L\big((t-a)^+\big)\big)$ denotes a generic sub-diffusion process, and $\mathbb H=\{\mathcal H_t^a\}_{0\leq t\leq T}$ denotes the natural augmented filtration generated by the process $X_0+W\big(L\big((t-R_0)^+\big)\big)$, with $R_0=a$. By solving this system, we can determine $(\hat{x},\hat{y}_1,y_2)=(\mathbb E[\alpha],\mathbb E[\zeta],\xi)$. The existence and uniqueness of the solution to this consistency condition system will be discussed in Section \ref{Mean-field FBSDE}.

\section{Well-posedness of Mean-field FBSDE Driven by Sub-diffusion}\label{Mean-field FBSDE}

In this section, we first consider a general mean-field forward-backward stochastic differential equation (MF-FBSDE) driven by sub-diffusion. By employing the discounting technique developed by Pardoux and Tang in \cite{PT1999}, we establish the existence and uniqueness of its solution.

The general MF-FBSDE driven by sub-diffusion is given as follows.
\begin{align}\label{general FBSDE}
	\left\{\begin{aligned}
		&\d X=b\big(t, X, \mathbb{E}X, \mathbb{E}\big[Y|\mathcal{H}_t^{a}\big], \mathbb{E}Y\big)\d t+\delta\big(t, \mathbb{E}\big[Z|\mathcal{H}_t^{a}\big], \mathbb{E}Z\big)\d L\big((t - a)^+\big)\\
		&\qquad\quad+\sigma\big(t, X, \mathbb{E}X, \mathbb{E}\big[Y|\mathcal{H}_t^{a}\big], \mathbb{E}Y, \mathbb{E}\big[Z|\mathcal{H}_t^{a}\big], \mathbb{E}Z\big)\d W\big(L\big((t - a)^+\big)\big),\\
		&\d Y=-f\big(t, X, \mathbb{E}X, Y, \mathbb{E}Y\big)\d t - g\big(t, Z, \mathbb{E}Z\big)\d L\big((t - a)^+\big) 
		+ Z\d W\big(L\big((t - a)^+\big)\big),\\
		&X(0)=x_0,\quad Y(T)=h\big(X(T), \mathbb{E}X(T)\big),
	\end{aligned}\right.
\end{align}
where, for each fixed $x,\hat{x}\in\mathbb R^n$ and $y,\tilde y,\hat y,z,\tilde z,\hat z\in\mathbb R^m$, the coefficient processes
$b(\cdot,x,\hat x,\tilde y,\hat y)$,
$\delta(\cdot,\tilde z,\hat z)$,
$\sigma(\cdot,x,\hat x,\tilde y,\hat y,\tilde z,\hat z)$,
$f(\cdot,x,\hat x,y,\hat y)$, and
$g(\cdot,z,\hat z)$
are $\{\mathcal H_t^a\}$-progressively measurable on $\Omega\times[0,T]$, and $h(x,\hat x)$ is $\mathcal H_T^a$-measurable. Moreover, the functions $b$, $\delta$, $\sigma$, $f$, $g$, and $h$ are continuous with respect to their variables $(x,\hat x,y,\tilde y,\hat y,z,\tilde z,\hat z)\in\mathbb R^{2n}\times\mathbb R^{6m}$ and satisfy the following assumption:
\begin{assumption}\label{continuity condition}
	\begin{enumerate}[label=(\roman*)]
		\item There exist $\lambda_1, \lambda_2\in\mathbb R$ such that for all $t, x, x_1, x_2, \hat x, \tilde y, y_1, y_2, \hat y$, and a.s.
		\begin{align*}
			&\big\langle b(t, x_1, \hat x, \tilde y, \hat y) - b(t, x_2, \hat x, \tilde y, \hat y), x_1 - x_2 \big\rangle \le \lambda_1 \vert x_1 - x_2 \vert^2, \\
			&\big\langle f(t, x, \hat x, y_1, \hat y) - f(t, x, \hat x, y_2, \hat y), y_1 - y_2 \big\rangle \le \lambda_2 \vert y_1 - y_2 \vert^2.
		\end{align*}
		\item There exist positive constants $k, k_i, i=1,\cdots,18$ such that for all $t, x, x_1, x_2, \hat x, \hat x_1, \hat x_2, y, \tilde y,$ $\tilde y_1, \tilde y_2, \hat y, \hat y_1, \hat y_2$, $z_1, z_2, \tilde z_1, \tilde z_2, \hat z_1, \hat z_2$, and a.s.
		\begin{align*}
			&|b(t, x, \hat x_1, \tilde y_1, \hat y_1) - b(t, x, \hat x_2, \tilde y_2, \hat y_2)| \le k_1 |\hat x_1 - \hat x_2| + k_2 |\tilde y_1 - \tilde y_2| + k_3 |\hat y_1 - \hat y_2|, \\
			&|b(t, x, \hat x, \tilde y, \hat y)| \le |b(t, 0, \hat x, \tilde y, \hat y)| + k(1 + |x|), \\
			&|\delta(t, \tilde z_1, \hat z_1) - \delta(t, \tilde z_2, \hat z_2)| \le k_4 |\tilde z_1 - \tilde z_2| + k_5 |\hat z_1 - \hat z_2|, \\
			&|\sigma(t, x_1, \hat x_1, \tilde y_1, \hat y_1, \tilde z_1, \hat z_1) - \sigma(t, x_2, \hat x_2, \tilde y_2, \hat y_2, \tilde z_2, \hat z_2)|^2 \le k_6^2 |x_1 - x_2|^2 + k_7^2 |\hat x_1 - \hat x_2|^2 \\
			&+ k_8^2 |\tilde y_1 - \tilde y_2|^2 + k_9^2 |\hat y_1 - \hat y_2|^2 + k_{10}^2 |\tilde z_1 - \tilde z_2|^2 + k_{11}^2 |\hat z_1 - \hat z_2|^2, \\
			&|f(t, x_1, \hat x_1, y, \hat y_1) - f(t, x_2, \hat x_2, y, \hat y_2)| \le k_{12} |x_1 - x_2| + k_{13} |\hat x_1 - \hat x_2| + k_{14} |\hat y_1 - \hat y_2|, \\
			&|f(t, x, \hat x, y, \hat y)| \le |f(t, x, \hat x, 0, \hat y)| + k(1 + |y|), \\
			&|g(t, z_1, \hat z_1) - g(t, z_2, \hat z_2)| \le k_{15} |z_1 - z_2| + k_{16} |\hat z_1 - \hat z_2|, \\
			&|h(x_1, \hat x_1) - h(x_2, \hat x_2)|^2 \le k_{17}^2 |x_1 - x_2|^2 + k_{18}^2 |\hat x_1 - \hat x_2|^2.
		\end{align*}
		\item The following holds:
		\begin{align*}
			&\mathbb{E}\int_{0}^{T} |b(t,0,0,0,0)|^{2} \d t + \mathbb{E}\int_{0}^{T} |\delta(t,0,0)|^{2} \d L\big((t - a)^+\big) + \mathbb{E}\int_{0}^{T} |\sigma(t,0,0,0,0,0,0)|^{2} \d t\\
			&+ \mathbb{E}\int_{0}^{T} |f(t,0,0,0,0)|^{2} \d t + \mathbb{E}\int_{0}^{T} |g(t,0,0)|^{2} \d L\big((t - a)^+\big) + \mathbb{E}|h(0,0)|^{2} < \infty.
		\end{align*}
	\end{enumerate}
\end{assumption}

For $a\in[0,T)$, we define
$\widetilde{\mathbb H}=\{\widetilde{\mathcal H}_t^a\}_{0\leq t\leq T}
:=\{\widetilde{\mathcal G}_{L((t-a)^+)}^W\}_{0\leq t\leq T}$. Let $\mathcal{M}_{\widetilde{\mathbb H}}^2[0,T]$ denote the space of pairs of $\{\widetilde{\mathcal H}_t^a\}$-progressively measurable $\mathbb R^m\times\mathbb R^m$-valued processes $(Y(\cdot),Z(\cdot))$ satisfying $Z(t)=Z(t)\mathbf{1}_{\{\widetilde{R}^a(t)=0\}}$ and
$$
\mathbb E\left[\int_0^T |Y(t)|^2\d t+\int_0^T |Z(t)|^2\d L((t-a)^+)\right]<\infty.
$$
For any $\lambda>0$, we define a norm on $\mathcal{M}_{\widetilde{\mathbb H}}^2[0,T]$ by
\begin{align*}
	\|(Y,Z)\|_\lambda:=\left(\mathbb E\left[\int_0^T e^{-\lambda t}|Y(t)|^2 \d t
	+\int_0^T e^{-\lambda t}|Z(t)|^2 \d L((t-a)^+)\right]\right)^{1/2}.
\end{align*}
This norm is equivalent to the standard norm $\|\cdot\|_0$ on $\mathcal{M}_{\widetilde{\mathbb H}}^2[0,T]$.

\begin{theorem}\label{FBSDE solution}
	Suppose that Assumption \ref{continuity condition} holds and
	$$
	2\lambda_1+2\lambda_2
	<-2k_1-2\kappa^{-1}(k_6^2+k_7^2)-2k_{14}
	-\kappa^{-1}(k_{15}+k_{16})^2.
	$$
	Then there exists a constant $\varepsilon>0$, depending on $\kappa$, $\lambda_1$, $\lambda_2$, and $k_i$, $i=1,6,7,12,13,14,15,16,17,18$, such that, if $k_i \in [0,\varepsilon],\ i=2,3,4,5,8,9,10,11$,
	the MF-FBSDE \eqref{general FBSDE} admits a unique adapted solution
	$
	(X(\cdot),Y(\cdot),Z(\cdot))
	\in L^2_{\mathbb H}(0,T;\mathbb R^n)
	\times\mathcal M_{\widetilde{\mathbb H}}^2[0,T].
	$
\end{theorem}
Before presenting the proof of Theorem \ref{FBSDE solution}, we establish several auxiliary lemmas, whose proofs are deferred to Appendix \ref{A1}.
\begin{lemma}\label{lemma1}
	Suppose that Assumption \ref{continuity condition} holds. For any given pair $\big(Y(\cdot), Z(\cdot)\big)\in \mathcal{M}_{\widetilde{\mathbb H}}^2[0, T]$, the forward equation in \eqref{general FBSDE} admits a unique solution $X(\cdot)\in L^2_{\mathbb{H}}(0, T; \mathbb{R}^n)$. Furthermore, let $X_i(\cdot)$ be the solution of the forward equation corresponding to $(Y_i(\cdot), Z_i(\cdot)) \in \mathcal{M}_{\widetilde{\mathbb H}}^2[0, T]$, $i = 1, 2$. Then, for all $\lambda \in \mathbb{R}$, $K_1, K_2 > 0$, we have
	\begin{equation}\label{FBSDE-SDE-1}
		\begin{aligned}
			&\mathbb E\int_{0}^{T}e^{-\lambda t}|X_1-X_2|^2\d t\\
			\leq&\frac{1-e^{-\overline{\lambda}_1 T}}{\overline{\lambda}_1}\left[\left(K_1k_2^2+K_1k_3^2+2\kappa^{-1}k_8^2+2\kappa^{-1}k_9^2\right)\mathbb E\int_{0}^{T}e^{-\lambda t}|Y_1-Y_2|^2\d t\right.\\
			&\qquad\qquad\quad\left.+\left(K_2k_4^2+K_2k_5^2+2\kappa^{-1}k_{10}^2+2\kappa^{-1}k_{11}^2\right)\mathbb E\int_{0}^{T}e^{-\lambda t}|Z_1-Z_2|^2\d L\big((t - a)^+\big)\right]
		\end{aligned}
	\end{equation}
	where $\bar\lambda_1=\lambda-2\lambda_1-2k_1-2K_1^{-1}-2\kappa^{-1}(K_2^{-1}+k_6^2+k_7^2)$. 
	If $\overline{\lambda}_1 > 0$, we have
	\begin{equation}\label{FBSDE-SDE-2}
		\begin{aligned}
			e^{-\lambda T}\mathbb E|X_1(T)-X_2(T)|^2
			\leq&\left(K_1k_2^2+K_1k_3^2+2\kappa^{-1}k_8^2+2\kappa^{-1}k_9^2\right)\mathbb E\int_{0}^{T}e^{-\lambda t}|Y_1-Y_2|^2\d t\\
			&+\left(K_2k_4^2+K_2k_5^2+2\kappa^{-1}k_{10}^2+2\kappa^{-1}k_{11}^2\right)\mathbb E\int_{0}^{T}e^{-\lambda t}|Z_1-Z_2|^2\d L\big((t - a)^+\big).
		\end{aligned}
	\end{equation}
\end{lemma}

\begin{lemma}\label{lemma2}
	Suppose that Assumption \ref{continuity condition} holds. For any given $X(\cdot)\in L^2_{\mathbb{H}}(0, T; \mathbb{R}^n)$, the backward equation in \eqref{general FBSDE} admits a unique solution $\big(Y(\cdot), Z(\cdot)\big)\in \mathcal{M}_{\widetilde{\mathbb H}}^2[0, T]$. Furthermore, let $(Y_i(\cdot), Z_i(\cdot))$ be the solution of the forward equation corresponding to $X_i(\cdot) \in L^2_{\mathbb{H}}(0, T; \mathbb{R}^n)$, $i = 1, 2$. Then, for all $\lambda \in \mathbb{R}$, $K_3 > 0$ and $0 < K_4 < 1$, we have
	\begin{align}\label{FBSDE-M2-1}
		&\mathbb E\int_{0}^{T}e^{-\lambda t}|Y_1-Y_2|^2\d t\nonumber\\
		\leq&\frac{1-e^{-\bar{\lambda}_2T}}{\bar{\lambda}_2}\bigg[\left(k_{17}^2+k_{18}^2\right)e^{-\lambda T}\mathbb E|X_1(T)-X_2(T)|^2
		+K_3\left(k_{12}^2+k_{13}^2\right)\mathbb E\int_{0}^{T}e^{-\lambda s}|X_1-X_2|^2\d s\bigg],
	\end{align}
	where $\bar{\lambda}_2=-\lambda-2\lambda_2-2k_{14}-2K_3^{-1}-\kappa^{-1}K_4^{-1}(k_{15}+k_{16})^2$. If $\overline{\lambda}_2 > 0$, we have
	\begin{align}\label{FBSDE-M2-2}
		&\mathbb E\int_{0}^{T}e^{-\lambda s}|Z_1-Z_2|^2\d L\big((s - a)^+\big)\nonumber\\
		\leq&\frac{1}{1-K_4}\bigg[\big(k_{17}^2+k_{18}^2\big)e^{-\lambda T}\mathbb E |X_1(T)-X_2(T)|^2 
		+K_3\big(k_{12}^2+k_{13}^2\big)\mathbb E\int_{0}^{T}e^{-\lambda s}|X_1-X_2|^2\d s\bigg],
	\end{align}
\end{lemma}

\noindent{\bf Proof of Theorem \ref{FBSDE solution}.}
By Lemmas \ref{lemma1} and \ref{lemma2}, we can define two mappings, $\Psi_1$ and $\Psi_2$. Specifically, $\Psi_1$ is defined through the forward equation in \eqref{general FBSDE}: for any $(Y,Z)\in\mathcal{M}_{\widetilde{\mathbb H}}^2[0,T]$, we have
$
X=\Psi_1(Y,Z)\in L^2_{\mathbb H}(0,T;\mathbb R^n).
$
Similarly, $\Psi_2$ is defined through the backward equation in \eqref{general FBSDE}: for any $X\in L^2_{\mathbb H}(0,T;\mathbb R^n)$, we have
$
(Y,Z)=\Psi_2(X)\in\mathcal{M}_{\widetilde{\mathbb H}}^2[0,T].
$
We then define the composite mapping $\Psi:=\Psi_2\circ\Psi_1$, which maps $\mathcal{M}_{\widetilde{\mathbb H}}^2[0,T]$ into itself.
Thus, it suffices to show that $\Psi$ is a contraction mapping with respect to the norm $\|\cdot\|_\lambda$. For $(Y_i,Z_i)\in\mathcal{M}_{\widetilde{\mathbb H}}^2[0,T]$, let
$$
X_i:=\Psi_1(Y_i,Z_i),\qquad
(\overline Y_i,\overline Z_i):=\Psi(Y_i,Z_i),
\quad i=1,2.
$$
Since we have 
\begin{align*}
	2\lambda_1+2\lambda_2<-2k_1-2\kappa^{-1}(k_6^2+k_7^2)-2k_{14}-\kappa^{-1}(k_{15}+k_{16})^2
\end{align*}
then we choose suitable $\lambda\in \mathbb{R}$, sufficiently large positive constants $K_i>0, i=1,2,3$, and a constant $K_4\in (0,1)$ that is sufficiently close to $1$, such that $$\overline{\lambda}_1>0,\quad \overline{\lambda}_2>0.$$ 
Let $\hat X=X_1-X_2$, $\hat Y=Y_1-Y_2$, $\hat Z=Z_1-Z_2$. From Lemmas \ref{lemma1} and \ref{lemma2}, we have
\begin{align}\label{contract map}
	&\left\|(\overline{Y}_1-\overline{Y}_2, \overline{Z}_1-\overline{Z}_2)\right\|_\lambda^2 \nonumber\\
	\leq &\left[\frac{1}{\overline{\lambda}_2} + \frac{1}{1-K_4} \right] \bigg[ \left(k_{17}^2+k_{18}^2\right)e^{-\lambda T}\mathbb E|\hat X(T)|^2 + K_3\left(k_{12}^2+k_{13}^2\right)\mathbb E\int_{0}^{T}e^{-\lambda t}|\hat X|^2\d t \bigg]\nonumber\\
	\leq& \left[\frac{1}{\overline{\lambda}_2} + \frac{1}{1-K_4} \right]
	\left[\left(k_{17}^2+k_{18}^2\right) + \frac{1}{\overline{\lambda}_1} K_3\left(k_{12}^2+k_{13}^2\right)\right]\nonumber \\
	&\times \Big[\left(K_1(k_2^2+k_3^2)+2\kappa^{-1}(k_8^2+k_9^2)\right)\vee\left(K_2(k_4^2+k_5^2)+2\kappa^{-1}(k_{10}^2+k_{11}^2)\right)\Big] \big\|(\hat Y, \hat Z)\big\|_\lambda^2 .
\end{align}
Therefore, we can obtain a $\varepsilon$ depending on $\kappa, \lambda_1, \lambda_2, k_1, k_6, k_7, k_{12}, k_{13}, k_{14}, k_{15}, k_{16}, k_{17}, k_{18}$ such that the mapping $\Psi$ is a contraction when $k_2, k_3, k_4, k_5, k_8, k_9, k_{10}, k_{11}\in [0,\varepsilon]$. 
This completes the proof of Theorem \ref{FBSDE solution}.\qed

By setting $X=\alpha$, $Y=(\beta,\zeta,\xi)^\top$, and $Z=(\gamma,\eta,\vartheta)^\top$, the consistency condition system \eqref{consistency condition system} can be rewritten as follows:
\begin{align}\label{CC-FBSDE}
	\left\{\begin{aligned}
		&\d X=\Big[AX+\mathbb B_1\mathbb{E}\big[Y|\mathcal{H}_t^{a}\big]+F\mathbb{E}X\Big]\d t+\mathbb B_2\mathbb{E}\big[Z|\mathcal{H}_t^{a}\big]\d L\big((t - a)^+\big)\\
		&\qquad\quad+\Big[\mathbb D_1\mathbb{E}\big[Y|\mathcal{H}_t^{a}\big]+\mathbb D_2\mathbb{E}\big[Z|\mathcal{H}_t^{a}\big]\mathbf{1}_{\{\widetilde{R}^a(t)=0\}}\Big]\d W\big(L\big((t - a)^+\big)\big),\\
		&\d Y=-\Big[\mathbb AY+\mathbb Q X+\mathbb F\mathbb EY+\mathbb H \mathbb EX\Big]\d t + Z\d W\big(L\big((t - a)^+\big)\big),\\
		&X(0)=x_0,\quad Y(T)=\mathbb G X(T)+\widetilde{\mathbb H} \mathbb EX(T),
	\end{aligned}\right.
\end{align} 
where,
\begin{align*}
	&\mathbb B_1= \begin{pmatrix}
		B\widehat R^{-1}B^\top & 0 & 0 
	\end{pmatrix},\quad \mathbb B_2= \begin{pmatrix}
		B\widehat R^{-1}D^\top & 0 & 0 
	\end{pmatrix},\\
	&\mathbb D_1= \begin{pmatrix}
		D\widehat R^{-1}B^\top & 0 & 0 
	\end{pmatrix},\quad \mathbb D_2= \begin{pmatrix}
		\kappa^{-1}D\widehat R^{-1} D^\top & 0 & 0 
	\end{pmatrix},\\
	&\mathbb A = \begin{pmatrix}
		A^\top & 0 & F^\top \\
		0 & A^\top & 0 \\
		0 & 0 & A^\top+F^\top \\
	\end{pmatrix},\quad \mathbb F = \begin{pmatrix}
		0 & -F^\top & 0 \\
		0 & 0 & 0 \\
		0 & F^\top & 0 \\
	\end{pmatrix},\\
	&\mathbb Q = \begin{pmatrix}
		-Q \\
		Q\\
		0
	\end{pmatrix},\quad
	\mathbb H = \begin{pmatrix}
		-\mathcal H(H,Q)\\
		0 \\
		\mathcal H(H,Q) 
	\end{pmatrix},\quad
	\mathbb G = \begin{pmatrix}
		-G \\ G \\ 0 
	\end{pmatrix},\quad
	\widetilde{\mathbb H} = \begin{pmatrix}
		-\mathcal H(\Gamma,G) \\ 0 \\ \mathcal H(\Gamma,G) 
	\end{pmatrix}.
\end{align*}
Denote by $A^*$ and $\mathbb A^*$ the largest eigenvalues of the symmetric matrices  $\frac{1}{2}(A+A^\top)$ and $\frac{1}{2}(\mathbb A+\mathbb A^\top)$, respectively. Let 
\begin{align*}
	&\lambda_1=\sup_{t\in[0,T]}A^*(t),\quad \lambda_2=\sup_{t\in[0,T]}\mathbb A^*(t),\quad k_1=\sup_{t\in[0,T]}\|F(t)\|,\quad k_2=\sup_{t\in[0,T]}\|B(t)\|^2\|R_1(t)^{-1}\|,\\
	&k_4=\sup_{t\in[0,T]}\|B(t)\|\|D(t)\|\|R_1(t)^{-1}\|,\quad
	k_8=\sup_{t\in[0,T]}\|B(t)\|\|D(t)\|\|R_1(t)^{-1}\|, \\
	&k_{10}=\sup_{t\in[0,T]}\kappa^{-1}\|D(t)\|^2\|R_1(t)^{-1}\|,\quad k_{12}=\sup_{t\in[0,T]}\|\mathbb Q(t)\|, \quad  k_{13}=\sup_{t\in[0,T]}\|\mathbb H(t)\|, \\
	&k_{14}=\sup_{t\in[0,T]}\|\mathbb F(t)\|, \quad  k_{17}=\|\mathbb G\|, \quad  k_{18}=\|\widetilde{\mathbb H}\|.
\end{align*}
Furthermore, all other coefficients are zero. It follows from Theorem \ref{FBSDE solution} that the consistency condition system admits a unique solution.
\begin{theorem}\label{well-posedness of CC}
	Suppose that $$\lambda_1+\lambda_2<-k_1-k_{14}.$$ 
	Then there exists a constant $\varepsilon>0$, depending on $\kappa$, $\lambda_1$, $\lambda_2$, and $k_i$, $i=1,12,13,14,17,18$, such that, if $k_i \in [0,\varepsilon],\ i=2,4,8,10$,
	the consistency condition system \eqref{CC-FBSDE} admits a unique adapted solution
	$
	(X(\cdot),Y(\cdot),Z(\cdot))
	\in L^2_{\mathbb H}(0,T;\mathbb R^n)
	\times\mathcal M_{\widetilde{\mathbb H}}^2[0,T].
	$
\end{theorem}

\section{Asymptotic $\varepsilon$-optimality}\label{Asymptotic optimality}

By solving the auxiliary control problem together with the consistency condition system, the decentralized optimal strategy profile $\tilde{u}=(\tilde{u}_1,\ldots,\tilde{u}_N)$ is characterized as follows:
\begin{align}\label{optimal strategy}
	\begin{aligned}
		\tilde u_i(t)&=\widehat{R}(t)^{-1}
		\Big[B(t)^\top \mathbb{E}\big[p_i(t)|\mathcal{F}_t^{a,i}\big]+\kappa^{-1}D(t)^\top \mathbb{E}\big[q_i(t)|\mathcal{F}_t^{a,i}\big]\mathbf{1}_{\{\widetilde{R}_i^a(t)=0\}}\Big]
		=:\varphi(p_i(t),q_i(t)),\  t\in[0,T].
	\end{aligned}
\end{align}
Here, the pair $(p_i,q_i)$ satisfies the following forward-backward stochastic differential system:
\begin{align}\label{limit state}
	\left\{\begin{aligned}
		&\d x_i=\Big[A x_i+B\varphi(p_i,q_i)+F\mathbb{E}\alpha\Big]\d t+D\varphi(p_i,q_i)\d W_i\big(L_i\big((t - a)^+\big)\big),\\
		&\d p_i=-\Big[A^\top p_i-Qx_i-F^\top \mathbb{E} \zeta-F^\top \xi-\mathcal{H}(H, Q)\mathbb{E}\alpha\Big]\d t+q_i \d W_i\big(L_i\big((t - a)^+\big)\big),\\
		& x_i(0)=x_0,\ p_i(T)=-Gx_i(T)-\mathcal{H}(\Gamma, G)\mathbb{E}\alpha(T), 
	\end{aligned}\right.
\end{align}
where $(\alpha,\zeta,\xi)$ is the solution to the consistency condition system \eqref{consistency condition system}.

In this section, we verify the $\varepsilon$-social optimality of $\tilde{u}$ through the following three steps.

First, we consider individual perturbations of the agents' strategies and compute the corresponding first variations of the social cost functional. As in the variational decomposition approach developed in Section \ref{Variational decomposition}, there are error terms between the variation of the social cost functional induced by each agent's control perturbation and the variation of the corresponding decentralized auxiliary cost functional.
Next, we establish estimates for these error terms.
Finally, we derive a quadratic representation of the social cost functional. Using this representation, we aggregate the variations induced by the individual agents' control perturbations and thereby establish the $\varepsilon$-social optimality of $\tilde{u}$.

\medskip

\textbf{Step 1:} We first consider individual perturbations of the strategy of each agent $\mathcal A_i$.

The realized states $(\tilde x_1,..., \tilde x_N)$ corresponding to the decentralized optimal strategies $(\tilde u_1,..., \tilde u_N)$ are given by
\begin{align}\label{tilde xi}
	\left\{\begin{aligned}
		&\d\tilde x_j=\Big[A\tilde x_j+B\varphi(p_j,q_j)+F\tilde x^{(N)}\Big]\d t+D\varphi(p_j,q_j)\d W_j\big(L_j\big((t - a)^+\big)\big),\\
		&\tilde x_j(0)=x_0,\ 1\leq j\leq N, 
	\end{aligned}\right.
\end{align}
where $\tilde x^{(N)}=\frac{1}{N}\sum_{j=1}^{N}\tilde x_j$. Suppose that agent $\mathcal A_i$ deviates from its decentralized optimal strategy by applying a perturbed control $u_i\in\mathcal U_a^{i,d}$, while all other agents $\mathcal A_j$, $j\neq i$, retain their decentralized strategies $\tilde{u}_j$. Under this perturbation, the realized states satisfy the following system:
\begin{align}\label{check xi}
	\left\{\begin{aligned}
		&\d\check x_i=\Big[A\check x_i+Bu_i+F\check x^{(N)}\Big]\d t+Du_i\d W_i\big(L_i\big((t - a)^+\big)\big),\\
		&\d\check x_j=\Big[A\check x_j+B\varphi(p_j,q_j)+F\check x^{(N)}\Big]\d t+D\varphi(p_j,q_j)\d W_j\big(L_j\big((t - a)^+\big)\big),\\
		&\check x_i(0)=x_0,\ \check x_j(0)=x_0,\ 1\leq j\leq N,\ j\neq i,
	\end{aligned}\right.
\end{align}
where $\check x^{(N)}=\frac{1}{N}\sum_{j=1}^{N}\check x_j$. 
Next, we denote by $(\tilde{l}_1,\ldots,\tilde{l}_N)$ the frozen states, which are given by the state equations of the decentralized auxiliary control problems:
\begin{align}\label{tilde li}
	\left\{\begin{aligned}
		&\d\tilde l_j=\Big[A\tilde l_j+B\varphi(p_j,q_j)+F\mathbb{E}\alpha\Big]\d t+D\varphi(p_j,q_j)\d W_j\big(L_j\big((t - a)^+\big)\big),\\
		&\tilde l_j(0)=x_0,\ 1\leq j\leq N. 
	\end{aligned}\right.
\end{align}
We then apply the same control perturbation to agent $\mathcal A_i$. Since the mean-field term in the auxiliary control problems is fixed, the perturbation of agent $\mathcal A_i$'s control does not affect the frozen states of the other agents. Therefore, only the frozen state of agent $\mathcal A_i$ changes, and it satisfies the following equation:
\begin{align*}
	\left\{\begin{aligned}
		&\d\check l_i=\Big[A\check l_i+Bu_i+F\mathbb{E}\alpha\Big]\d t+Du_i\d W_i\big(L_i\big((t - a)^+\big)\big),\\
		&\check l_i(0)=x_0.
	\end{aligned}\right.
\end{align*}

Let $\delta u_i = u_i-\tilde u_i$, $\delta l_{i} = \check l_i-\tilde l_i$, $\delta x_{i} = \check x_i-\tilde x_i$, $\delta x_{j,i} = \check x_j-\tilde x_j$, $j\neq i$.
Similar to the variational analysis in Section \ref{Variational decomposition}, we introduce the following limiting marginal state equations:
\begin{equation}\label{limit marginal state}
	\left\{\begin{aligned}
		&\d x_j^*(t)=\Big[A(t)x_j^*(t)+F(t)\delta x_i(t)+F(t)x^{**}(t)\Big]\d t,\quad x_j^*(0)=0,\quad j\neq i\\
		&\d x^{**}(t)=\Big[ \big(A(t)+F(t)\big) x^{**}(t)+F(t)\delta x_i(t)\Big]\d t,\quad x^{**}(0)=0.
	\end{aligned}\right.\end{equation}
We also introduce the corresponding adjoint equations:
\begin{equation*}\left\{\begin{aligned}
		&\d y_1^j=-\Big[Q\tilde x_j+A^\top y_1^j\Big] \d t+z_{1}^{jj}\d W_j\big(L_j\big((t - a)^+\big)\big)+\sum_{k=1,k\neq j}^Nz_{1}^{jk}\d W_k\big(L_k\big((t - a)^+\big)\big),\\
		&\d y_2=-\Big[A^\top y_2 +F^\top y_2+F^\top \mathbb E\zeta +\mathcal H(H,Q)\mathbb{E}\alpha\Big]\d t,\\
		&y_1^j(T)= G\tilde x_j(T),\ j\neq i,\ y_2(T)=\mathcal H(\Gamma,G)\mathbb{E}\alpha(T).
	\end{aligned}\right.\end{equation*}
Then, we have
\begin{equation*}
	\begin{aligned}
		\delta \mathcal J_{soc}^{(N)}(\delta u_{i})=&\mathbb E\bigg\{\int_0^T\Big[\big\langle Q\tilde l_i,\delta l_i\big\rangle+\big\langle \Xi, \delta l_i\big\rangle+\big\langle R_1\tilde u_i,\delta u_i\big\rangle\Big] \d t+\int_0^T\big\langle R_2\tilde u_i,\delta u_i\big\rangle \d L_i\big((t - a)^+\big)
		\\
		&\quad+\big\langle G\tilde l_i(T),\delta l_i(T)\big\rangle+\big\langle \Lambda, \delta l_i(T)\big\rangle\bigg\}+\sum_{l=1}^{6}\varepsilon_l,
	\end{aligned}
\end{equation*}
where the undetermined terms $(\hat{x}, \hat{y}_1, y_2)$ in $(\Lambda, \Xi)$ are determined from the consistency condition system; that is, 
\begin{equation*}\begin{aligned}
		&\Lambda=\mathcal H(\Gamma,G)\mathbb{E}\alpha(T),\quad \Xi=F^\top \mathbb E\zeta+F^\top \xi+\mathcal H(H,Q)\mathbb{E}\alpha,
\end{aligned}\end{equation*}
and
\begin{align*}
	\left\{\begin{aligned}
		\varepsilon_1=&\mathbb E\int_0^T\Big\langle \mathcal H(H,Q)\big(\tilde x^{(N)}-\mathbb{E}\alpha\big),N\delta x^{(N)}\Big\rangle \d t + \mathbb E \Big\langle\mathcal H(\Gamma,G)\big(\tilde x^{(N)}(T)-\mathbb{E}\alpha(T)\big),N\delta x^{(N)}(T)\Big\rangle,\\
		\varepsilon_2=&\mathbb E\int_0^T\frac{1}{N}\sum_{j\neq i}\Big\langle Q\tilde x_j, N\delta x_{j,i}-x^*_j\Big\rangle \d t + \frac{1}{N}\sum_{j\neq i}\mathbb E\Big\langle G\tilde x_j(T),N\delta x_{j,i}(T)-x^*_j(T)\Big\rangle,\\
		\varepsilon_3=&\mathbb{E}\int_0^T\Big\langle \mathcal H(H,Q)\mathbb{E}\alpha,\delta x_{-i}-x^{**}\Big\rangle \d t + \mathbb{E}\Big\langle \mathcal H(\Gamma,G)\mathbb{E}\alpha(T),\delta x_{-i}(T)-x^{**}(T)\Big\rangle,\\
		\varepsilon_4=&\mathbb E\int_0^T\Big\langle F^\top\Big(\frac{1}{N}\sum_{j\neq i}y_1^j-\mathbb E\zeta\Big),x^{**}\Big\rangle \d t,\\
		\varepsilon_5=&\mathbb E\int_0^T\Big\langle F^\top\Big(\frac{1}{N}\sum_{j\neq i}y_1^j-\mathbb E\zeta\Big),\delta x_i\Big\rangle \d t,\\ 
		{\varepsilon}_{6}=&\mathbb E\int_0^T\Big[\langle Q(\tilde x_i-\tilde l_i),\delta x_i\rangle+\big\langle Q\tilde l_i,\check x_i-\check l_i\big\rangle+\big\langle Q\tilde l_i,\tilde l_i-\tilde x_i\big\rangle+\big\langle \Xi, \check x_i-\check l_i\big\rangle+\big\langle \Xi, \tilde l_i-\tilde x_i\big\rangle\Big] \d t,\\
		&\quad+\mathbb E\Big[\big\langle G(\tilde x_i(T)-\tilde l_i(T)),\delta x_i(T)\big\rangle+\big\langle G\tilde l_i(T),\check x_i(T)-\check l_i(T)\big\rangle+\big\langle G\tilde l_i(T),\tilde l_i(T)-\tilde x_i(T)\big\rangle\\
		&\quad+\big\langle \Lambda, \check x_i(T)-\check l_i(T)\big\rangle+\big\langle \Lambda, \tilde l_i(T)-\tilde x_i(T)\big\rangle\Big].
	\end{aligned}\right.
\end{align*}

\medskip

{\bf Step 2:} We next establish several lemmas to estimate the error terms obtained in Step 1. Throughout the following, $L$ denotes a positive constant independent of $N$, which may vary from line to line.

\begin{lemma}\label{tilde xi li}
	Under Assumptions (H1) and (H2), we have
	\begin{align*}
		\sup_{1\leq i\leq N}\mathbb E\left[\sup_{0\leq t\leq T}|\tilde x_i|^2\right]\leq L,\ \sup_{1\leq i\leq N}\mathbb E\left[\sup_{0\leq t\leq T}|\tilde l_i|^2\right]\leq L.
	\end{align*}
\end{lemma}

\proof From \eqref{tilde xi}, using the Cauchy inequality, the Burkholder-Davis-Gundy (BDG) inequality and Lemma \ref{measure}, we have
\begin{align}\label{sup_x_i}
	\mathbb E\left[\sup_{0\leq r\leq s}|\tilde x_i|^2\right]\leq&2\mathbb E\sup_{0\leq r\leq s}\left|\int_{0}^{r}\Big[A\tilde x_i+B\varphi(p_i,q_i)+F\tilde x^{(N)}\Big]\d t\right|^2
	+2\mathbb E\sup_{0\leq t\leq s}\left|\int_{0}^{r}D\varphi(p_i,q_i)\d W_i\big(L_i\big((t - a)^+\big)\big)\right|^2\nonumber\\
	\leq&L\mathbb E\int_{0}^{s}\left(|\tilde x_i|^2+|\varphi(p_i,q_i)|^2+|\tilde x^{(N)}|^2\right)\d t
	+L\mathbb E\int_{0}^{s}|\varphi(p_i,q_i)|^2\d L_i\big((t - a)^+\big)\nonumber\\
	\leq&L\mathbb E\int_{0}^{s}|\tilde x_i|^2\d t+L\mathbb E\int_{0}^{s}\frac{1}{N}\sum_{i=1}^{N}|\tilde x_i|^2\d t+L\mathbb E\int_{0}^{s}|\varphi(p_i,q_i)|^2\d t.
\end{align}
Note that for all $0\leq i\leq N$, $(p_i(\cdot),q_i(\cdot))\in\mathcal{M}_{\widetilde{\mathbb F}^i}^2[0, T]$, and the pairs $(p_i,q_i)$ are identically distributed. It then follows that $\sup_{0\leq i\leq N}\mathbb E\int_{0}^{T}|\varphi(p_i,q_i)|^2\d t\leq L$. Therefore,
\begin{align*}
	\mathbb E\left[\sup_{0\leq t\leq s}\sum_{i=1}^{N}|\tilde x_i|^2\right]\leq&\sum_{i=1}^{N}\mathbb E\left[\sup_{0\leq t\leq s}|\tilde x_i|^2\right]\leq LN+L\mathbb E\int_{0}^{s}\sum_{i=1}^{N}|\tilde x_i|^2\d t,
\end{align*}
then by the Gronwall inequality, we have
\begin{align}\label{sum_x_i}
	\mathbb E\left[\sup_{0\leq t\leq T}\sum_{i=1}^{N}|\tilde x_i|^2\right]\leq LN.
\end{align}
Substituting \eqref{sum_x_i} into \eqref{sup_x_i} and applying Gronwall inequality again, we obtain
\begin{align*}
	\sup_{1\leq i\leq N}\mathbb E\left[\sup_{0\leq t\leq T}|\tilde x_i|^2\right]\leq L.
\end{align*}

Similarly, from \eqref{tilde li}, 
we have
\begin{align*}
	\mathbb E\left[\sup_{0\leq r\leq s}|\tilde l_i|^2\right]\leq&2\mathbb E\sup_{0\leq r\leq s}\left|\int_{0}^{r}\Big[A\tilde l_i+B\varphi(p_i,q_i)+F\mathbb{E}\alpha\Big]\d t\right|^2
	+2\mathbb E\sup_{0\leq r\leq s}\left|\int_{0}^{r}D\varphi(p_i,q_i)\d W_i\big(L_i\big((t - a)^+\big)\big)\right|^2\\
	\leq&L\mathbb E\int_{0}^{s}\left(|\tilde l_i|^2+|\varphi(p_i,q_i)|^2+|\mathbb{E}\alpha|^2\right)\d t
	+L\mathbb E\int_{0}^{s}|\varphi(p_i,q_i)|^2\d L_i\big((t - a)^+\big)\\
	\leq&L\mathbb E\int_{0}^{s}|\tilde l_i|^2\d t+L\int_{0}^{s}|\mathbb E\alpha|^2\d t+L.
\end{align*}
From \eqref{consistency condition system}, we can verify that $\mathbb E\left[\sup_{0\leq t\leq T}|\alpha(t)|^2\right]\leq L$. By the Gronwall inequality, the proof is complete.
\qed

\begin{lemma}\label{xN-Ealpha}
	Under Assumptions (H1) and (H2), we have
	\begin{align*}
		\mathbb E\left[\sup_{0\leq t\leq T}\Big|\tilde x^{(N)}-\mathbb{E}\alpha\Big|^2\right]\leq\frac{L}{N}.
	\end{align*}
\end{lemma}
\proof
Taking expectations on both sides of the first equation in \eqref{consistency condition system} and noting that $\mathbb E\varphi(\beta,\gamma)=\mathbb E\varphi(p_i,q_i), 0\leq i\leq N$, we have
\begin{align*}
	\left\{\begin{aligned}
		&\d\mathbb{E}\alpha=\Big[(A+F)\mathbb{E}\alpha+B\mathbb E\varphi(p_i,q_i)\Big]\d t, \\
		&\mathbb E\alpha(0)=x_0.
	\end{aligned}\right.
\end{align*}
Since $\tilde{x}^{(N)} = \frac{1}{N}\sum_{i=1}^{N}\tilde{x}_i$, it follows directly from \eqref{tilde xi} that
\begin{align*}
	\left\{\begin{aligned}
		&\d\tilde x^{(N)}=\Big[(A+F)\tilde x^{(N)}+\frac{1}{N}\sum_{i=1}^{N}B\varphi(p_i,q_i)\Big]\d t
		+\frac{1}{N}\sum_{i=1}^{N}D\varphi(p_i,q_i)\d W_i\big(L_i\big((t - a)^+\big)\big), \\
		&\tilde x^{(N)}(0)=x_0.
	\end{aligned}\right.
\end{align*}
Denote $\Delta x(t)=\tilde x^{(N)}(t)-\mathbb{E}\alpha(t)$. Then we have
\begin{align*}
	\left\{\begin{aligned}
		&\d\Delta x=\Big[(A+F)\Delta x+\frac{1}{N}\sum_{i=1}^{N}B\varphi(p_i,q_i)-B\mathbb E\varphi(p_i,q_i)\Big]\d t
		+\frac{1}{N}\sum_{i=1}^{N}D\varphi(p_i,q_i)\d W_i\big(L_i\big((t - a)^+\big)\big),\\
		&\Delta x(0)=0.
	\end{aligned}\right.
\end{align*}
By the Cauchy inequality and the BDG inequality, and noting that $\{(p_i,q_i), 1\leq i\leq N\}$ are independent and identically distributed, we have
\begin{align*}
	&\mathbb E\left[\sup_{0\leq r\leq s}|\Delta x|^2\right]\\
	\leq&2\mathbb E\sup_{0\leq r\leq s}\left|\int_{0}^{r}\Big[(A+F)\Delta x+\frac{1}{N}\sum_{i=1}^{N}B\varphi(p_i,q_i)-B\mathbb E\varphi(p_i,q_i)\Big]\d t\right|^2\\
	&+2\mathbb E\sup_{0\leq r\leq s}\left|\frac{1}{N}\sum_{i=1}^{N}\int_{0}^{r}D\varphi(p_i,q_i)\d W_i\big(L_i\big((t - a)^+\big)\big)\right|^2\\
	\leq&L\mathbb E\int_{0}^{s}\left(|\Delta x|^2+\left|\frac{1}{N}\sum_{i=1}^{N}\varphi(p_i,q_i)-\mathbb E\varphi(p_i,q_i)\right|^2\right)\d t
	+\frac{L}{N^2}\sum_{i=1}^{N}\mathbb E\int_{0}^{s}|\varphi(p_i,q_i)|^2\d L_i\big((t - a)^+\big)\\
	\leq&L\mathbb E\int_{0}^{s}|\Delta x|^2\d t+\frac{L}{N^2}\sum_{i=1}^{N}\mathbb E\int_{0}^{s}\left|\varphi(p_i,q_i)-\mathbb E\varphi(p_i,q_i)\right|^2\d t
	+\frac{L}{N^2}\sum_{i=1}^{N}\mathbb E\int_{0}^{s}|\varphi(p_i,q_i)|^2\d L_i\big((t - a)^+\big)\\
	\leq&L\mathbb E\int_{0}^{s}\sup_{0\leq r\leq t}|\Delta x|^2\d t+\frac{L}{N}.
\end{align*}
By the Gronwall's inequality, we obtain
\begin{align*}
	\mathbb E\left[\sup_{0\leq t\leq T}\Big|\tilde x^{(N)}-\mathbb{E}\alpha\Big|^2\right]\leq\frac{L}{N}.
\end{align*}
\qed

\begin{remark}
	The following estimates may depend on the control processes $u_i$. However, as will be shown later, this dependence can be controlled by the bound in \eqref{uibound}.
\end{remark}

\begin{lemma}
	Under Assumptions (H1) and (H2), let $L(u_i)=L+L\mathbb E\int_{0}^{T}|u_i|^2\d t$, we have
	\begin{alignat*}{3}
		&\mathbb E\left[\sup_{0\leq t\leq T}|\delta x_i|^2\right]\leq L(u_i),&
		&\mathbb E\left[\sup_{0\leq t\leq T}|\delta x_{-i}|^2\right]\leq L(u_i),\\
		\sup_{1\leq j\leq N,j\neq i}&\mathbb E\left[\sup_{0\leq t\leq T}|\delta x_{j,i}|^2\right]\leq \frac{L(u_i)}{N^2},\quad&
		&\mathbb E\left[\sup_{0\leq t\leq T}|\delta x^{(N)}|^2\right]\leq \frac{L(u_i)}{N^2}.
	\end{alignat*}
\end{lemma}
\proof
Subtracting \eqref{tilde xi} from \eqref{check xi}, we obtain
\begin{align}\label{delta ij}
	\left\{\begin{aligned}
		&\d\delta x_i=\Big[A\delta x_i+B[u_i-\varphi(p_i,q_i)]+F\delta x^{(N)}\Big]\d t+D[u_i-\varphi(p_i,q_i)]\d W_i\big(L_i\big((t - a)^+\big)\big),\\
		&\d\delta x_{j,i}=\Big[A\delta x_{j,i}+F\delta x^{(N)}\Big]\d t,\\
		&\d \delta x_{-i}=\Big[A\delta x_{-i}+(N-1)F\delta x^{(N)}\Big]\d t,\\
		&\delta x_i(0)=0,\ \delta x_{-i}(0)=0,\ \delta x_j(0)=0,\ 1\leq j\leq N,\ j\neq i. 
	\end{aligned}\right.
\end{align}
By the Cauchy inequality and the BDG inequality, we have
\begin{align*}
	&\mathbb E\left[\sup_{0\leq r\leq s}|\delta x_i|^2\right]\\
	\leq&2\mathbb E\sup_{0\leq r\leq s}\left|\int_{0}^{r}\Big[A\delta x_i+B[u_i-\varphi(p_i,q_i)]+F\delta x^{(N)}\Big]\d t\right|^2
	+2\mathbb E\sup_{0\leq r\leq s}\left|\int_{0}^{r}D[u_i-\varphi(p_i,q_i)]\d W_i\big(L_i\big((t - a)^+\big)\big)\right|^2\\
	\leq&L\mathbb E\int_{0}^{s}\left(|\delta x_i|^2+|u_i-\varphi(p_i,q_i)|^2+|\delta x^{(N)}|^2\right)\d t
	+L\mathbb E\int_{0}^{s}|u_i-\varphi(p_i,q_i)|^2\d L_i\big((t - a)^+\big)\\
	\leq&L\mathbb E\int_{0}^{s}|\delta x_i|^2\d t+L\mathbb E\int_{0}^{s}\left(|u_i-\varphi(p_i,q_i)|^2+|\delta x^{(N)}|^2\right)\d t\\
	\leq&L(u_i)+L\mathbb E\int_{0}^{s}|\delta x_i|^2\d t+\frac{L}{N^2}\mathbb E\int_{0}^{s}|\delta x_{-i}|^2\d t,
\end{align*}
\begin{align*}
	\mathbb E\left[\sup_{0\leq r\leq s}|\delta x_{-i}|^2\right]\leq&\mathbb E\sup_{0\leq r\leq s}\left|\int_{0}^{r}\Big[A\delta x_{-i}+(N-1)F\delta x^{(N)}\Big]\d t\right|^2\\
	\leq&L\mathbb E\int_{0}^{s}(|\delta x_{-i}|^2+(N-1)^2|\delta x^{(N)}|^2)\d t\\
	\leq&L\mathbb E\int_{0}^{s}|\delta x_{-i}|^2\d t+LN^2\mathbb E\int_{0}^{s}|\delta x^{(N)}|^2\d t\\
	\leq&L\mathbb E\int_{0}^{s}|\delta x_{-i}|^2\d t+L\mathbb E\int_{0}^{s}|\delta x_i|^2\d t,
\end{align*}
and
\begin{align*}
	\mathbb E\left[\sup_{0\leq r\leq s}|\delta x_{j,i}|^2\right]\leq&\mathbb E\sup_{0\leq r\leq s}\left|\int_{0}^{r}\Big[A\delta x_{j,i}+F\delta x^{(N)}\Big]\d t\right|^2\\
	\leq&L\mathbb E\int_{0}^{s}|\delta x_{j,i}|^2\d t+L\mathbb E\int_{0}^{s}|\delta x^{(N)}|^2\d t\\
	\leq&L\mathbb E\int_{0}^{s}|\delta x_{j,i}|^2\d t+\frac{L}{N^2}\mathbb E\int_{0}^{s}|\delta x_{-i}|^2\d t+\frac{L}{N^2}\mathbb E\int_{0}^{s}|\delta x_i|^2\d t.
\end{align*}
We complete the proof using Gronwall's inequality.
\qed

\begin{lemma}
	Under Assumptions (H1) and (H2), let $L(u_i)=L+L\mathbb E\int_{0}^{T}|u_i|^2\d t$, we have
	\begin{align*}
		&\mathbb E\left[\sup_{0\leq t\leq T}|\delta x_{-i}-x^{**}|^2\right]\leq \frac{L(u_i)}{N^2},\quad
		\sup_{1\leq j\leq N,j\neq i}\mathbb E\left[\sup_{0\leq t\leq T}|N\delta x_{j,i}-x_j^*|^2\right]\leq \frac{L(u_i)}{N^2}.
	\end{align*}
\end{lemma}
\proof
Taking the difference between \eqref{limit marginal state} and \eqref{delta ij}, we have
\begin{equation*}
	\left\{\begin{aligned}
		&\d (\delta x_{-i}-x^{**})=\Big[(A+F)(\delta x_{-i}-x^{**})-F\delta x^{(N)}\Big]\d t,\\
		&\d(N\delta x_{j,i}-x_j^*)=\Big[A(N\delta x_{j,i}-x_j^*)+F(\delta x_{-i}-x^{**})\Big]\d t.
	\end{aligned}\right.
\end{equation*}
By applying standard moment estimates for the equations, together with the Cauchy inequality and Gronwall's inequality, the result follows immediately.
\qed

\begin{lemma}
	Under Assumptions (H1) and (H2), we have
	\begin{align*}
		\mathbb E\left[\sup_{0\leq t\leq T}\left|\frac{1}{N}\sum_{j\neq i}y_1^j-\mathbb E\zeta\right|^2\right]\leq \frac{L}{N}.
	\end{align*}
\end{lemma}

\proof
Recall that $\{y_1^j, 1\leq j\leq N, j\neq i\}$ satisfy the following BSDE:
\begin{align*}
	\left\{\begin{aligned}
		&\d y_1^j=-\Big[Q\tilde x_j+A^\top y_1^j\Big] \d t+z_{1}^{jj}\d W_j\big(L_j\big((t - a)^+\big)\big)+\sum_{k=1,k\neq j}^Nz_{1}^{jk}\d W_k\big(L_k\big((t - a)^+\big)\big),\\
		&y_1^j(T)= G\tilde x_j(T).
	\end{aligned}\right.
\end{align*}
Taking the expectation on both sides of the third equality in \eqref{consistency condition system}, we have
\begin{align*}
	\left\{\begin{aligned}
		&\d \mathbb E\zeta=-\Big[A^\top \mathbb E\zeta+Q\mathbb E\alpha\Big] \d t,\\
		&\mathbb E\zeta(T)= G\mathbb E\alpha(T).
	\end{aligned}\right.
\end{align*}
Therefore,
\begin{align}\label{sumy1j-Ezeta}
	&\d \left(\frac{1}{N}\sum_{j\neq i}y_1^j-\mathbb E\zeta \right)\nonumber\\
	=& -\left[\frac{1}{N}\sum_{j\neq i}\Big(Q\tilde x_j+A^\top y_1^j\Big)-\Big(Q\mathbb E\alpha+A^\top \mathbb E\zeta\Big) \right]\d t
	+\frac{1}{N}\sum_{j\neq i}\sum_{k=1}^Nz_{1}^{jk}\d W_k\big(L_k\big((t - a)^+\big)\big)\nonumber\\
	=&-\left[A^\top\Big(\frac{1}{N}\sum_{j\neq i}y_1^j-\mathbb E\zeta\Big) +Q\Big(\frac{1}{N}\sum_{j\neq i}\tilde x_j-\mathbb E\alpha\Big)\right]\d t
	+\frac{1}{N}\sum_{j\neq i}\sum_{k=1}^Nz_{1}^{jk}\d W_k\big(L_k\big((t - a)^+\big)\big).
\end{align}
For $\lambda >0 $, applying It\^o formula to $e^{\lambda t}\big|\frac{1}{N}\sum_{j\neq i}y_1^j-\mathbb E\zeta \big|^2$ and taking expectation, we have
\begin{align*}
	&\mathbb{E}\left|\frac{1}{N}\sum_{j\neq i}y_1^j(0)-\mathbb E\zeta(0) \right|^2-\mathbb{E}e^{\lambda T}\left|\frac{1}{N}\sum_{j\neq i}G\tilde x_j(T)-G\mathbb E\alpha(T) \right|^2\\
	=&-\mathbb{E}\int_{0}^{T}\lambda e^{\lambda t}\left|\frac{1}{N}\sum_{j\neq i}y_1^j-\mathbb E\zeta \right|^2\d t+L \mathbb{E}\int_{0}^{T}e^{\lambda t} \left|\frac{1}{N}\sum_{j\neq i}y_1^j-\mathbb E\zeta \right|^2\d t\\
	&+L \mathbb{E}\int_{0}^{T}e^{\lambda t} \left|\frac{1}{N}\sum_{j\neq i}\tilde x_j-\mathbb E\alpha\right|^2\d t-\frac{1}{N^2}\sum_{k=1}^N\mathbb E\int_{0}^{T}e^{\lambda t}\left|\sum_{j\neq i}z_{1}^{jk}\right|^2\d L_k\big((t - a)^+\big).
\end{align*}	
Take $\lambda=L+1$,
\begin{align*}
	&\mathbb E\int_{0}^{T}\left|\frac{1}{N}\sum_{j\neq i}y_1^j-\mathbb E\zeta \right|^2 \d t+\frac{1}{N^2}\sum_{k=1}^N\mathbb E\int_{0}^{T}\left|\sum_{j\neq i}z_{1}^{jk}\right|^2\d L_k\big((t - a)^+\big)\\
	\leq&e^{\lambda T}L\mathbb E\left|\frac{1}{N}\sum_{j\neq i}\tilde x_j(T)-\mathbb E\alpha(T) \right|^2+L \mathbb E\int_{0}^{T}e^{\lambda t} \left|\frac{1}{N}\sum_{j\neq i}\tilde x_j-\mathbb E\alpha\right|^2\d t.
\end{align*}
It follows from $\frac{1}{N}\sum_{j\neq i}\tilde x_j-\mathbb E\alpha=\tilde x^{(N)}(t)-\mathbb{E}\alpha(t)-\frac{1}{N}\tilde x_i$ that
\begin{align*}
	&\mathbb E\left[\sup_{0\leq t\leq T}\left|\frac{1}{N}\sum_{j\neq i}\tilde x_j-\mathbb E\alpha\right|^2\right]\leq 2\mathbb E\left[\sup_{0\leq t\leq T}|\tilde x^{(N)}(t)-\mathbb{E}\alpha(t)|^2\right] + \frac{2}{N^2}\mathbb E\left[\sup_{0\leq t\leq T}|\tilde x_i|^2\right].
\end{align*}
Combined with Lemma \ref{tilde xi li} and Lemma \ref{xN-Ealpha}, we have
\begin{align*}
	\mathbb E\left[\sup_{0\leq t\leq T}\left|\frac{1}{N}\sum_{j\neq i}\tilde x_j-\mathbb E\alpha\right|^2\right]\leq \frac{L}{N}.
\end{align*}
Therefore,
\begin{align*}
	\mathbb E\int_{0}^{T}\left|\frac{1}{N}\sum_{j\neq i}y_1^j-\mathbb E\zeta \right|^2 \d t+\frac{1}{N^2}\sum_{k=1}^N\mathbb E\int_{0}^{T}\left|\sum_{j\neq i}z_{1}^{jk}\right|^2\d L_k\big((t - a)^+\big)\leq \frac{L}{N}.
\end{align*}
Integrating both sides of \eqref{sumy1j-Ezeta} from $t$ to $T$, we have
\begin{align*}
	&G\left[\frac{1}{N}\sum_{j\neq i}\tilde x_j(T)-\mathbb E\alpha(T)\right] -\left[\frac{1}{N}\sum_{j\neq i}y_1^j(t)-\mathbb E\zeta(t)\right]\\
	=&-\int_{t}^{T}\left\{A^\top\left[\frac{1}{N}\sum_{j\neq i}y_1^j-\mathbb E\zeta\right] +Q\left[\frac{1}{N}\sum_{j\neq i}\tilde x_j-\mathbb E\alpha\right]\right\}\d t
	+\int_{t}^{T}\frac{1}{N}\sum_{j\neq i}\sum_{k=1}^Nz_{1}^{jk}\d W_k\big(L_k\big((s - a)^+\big)\big).
\end{align*}
By the Cauchy inequality and the BDG inequality, we have
\begin{align*}
	&\mathbb E\left[\sup_{0\leq t\leq T}\left|\frac{1}{N}\sum_{j\neq i}y_1^j(t)-\mathbb E\zeta(t)\right|^2\right]\\
	\leq&L\mathbb E\left|\frac{1}{N}\sum_{j\neq i}\tilde x_j(T)-\mathbb E\alpha(T)\right|^2
	+L\mathbb E\sup_{0\leq t\leq T}\left|\int_{t}^{T}\left\{A^\top\left[\frac{1}{N}\sum_{j\neq i}y_1^j-\mathbb E\zeta\right] +Q\left[\frac{1}{N}\sum_{j\neq i}\tilde x_j-\mathbb E\alpha\right]\right\}\d t\right|^2\\
	&+L\mathbb E\sup_{0\leq t\leq T}\left|\int_{t}^{T}\frac{1}{N}\sum_{k=1}^N\sum_{j\neq i}z_{1}^{jk}\d W_k\big(L_k\big((t - a)^+\big)\big)\right|^2\\
	\leq&L\mathbb E\left|\frac{1}{N}\sum_{j\neq i}\tilde x_j(T)-\mathbb E\alpha(T)\right|^2+L\mathbb E\int_{0}^{T}\left|\frac{1}{N}\sum_{j\neq i}y_1^j-\mathbb E\zeta\right|^2\d t+L\mathbb E\int_{0}^{T}\left|\frac{1}{N}\sum_{j\neq i}\tilde x_j-\mathbb E\alpha\right|^2\d t\\
	&+\frac{L}{N^2}\sum_{k=1}^N\mathbb E\int_{0}^{T}\left|\sum_{j\neq i}z_{1}^{jk}\right|^2\d L_k\big((t - a)^+\big).
\end{align*}
Thus, we obtain
\begin{align*}
	\mathbb E\left[\sup_{0\leq t\leq T}\left|\frac{1}{N}\sum_{j\neq i}y_1^j-\mathbb E\zeta\right|^2\right]\leq \frac{L}{N}.
\end{align*}
\qed
	
Similar to the proofs of the previous lemmas, we can also obtain the following result.
\begin{lemma}\label{tilde check xi-li}
	Under Assumptions (H1) and (H2), let $L(u_i)=L+L\mathbb E\int_{0}^{T}|u_i|^2\d t$, we have
	\begin{align*}
		\sup_{0\leq i\leq N}\mathbb E\left[\sup_{0\leq t\leq T}\big|\tilde x_i-\tilde l_i\big|^2\right]\leq \frac{L}{N}, \quad \mathbb E\left[\sup_{0\leq t\leq T}\big|\check x_i-\check l_i\big|^2\right]\leq \frac{L(u_i)}{N}.
	\end{align*}
\end{lemma}		
		
\medskip

{\bf Step 3:} Finally, we derive a quadratic representation of the team cost functional, which provides a tractable expression for the Fréchet derivatives of the social cost functional.

Finally, we give a quadratic representation of the team functional that gives a tractable fortiori formulation of Fréchet differentials of social cost. 
Let $\mathbf{x}=(x_1^\top,x_2^\top,\cdots,x_N^\top)^\top$, $\mathbf{u}=(u_1^\top,u_2^\top,\cdots,u_N^\top)^\top$. 
We define the team admissible strategy set by
$$
\widetilde{\mathcal{U}}_a^{c}= \left\{ \mathbf{u}(\cdot):[0,T]\times\Omega\to\mathbb{R}^{mN} \,\Big|\, u_i(\cdot) \in\mathcal{U}_a^{i,c}, 1\leq i\leq N\right\}.
$$
For any team admissible strategy $\mathbf{u}\in\widetilde{\mathcal{U}}_a^{c}$, the large-population system \eqref{state equation} can be rewritten as follows:
\begin{align}\label{team function}
	\left\{\begin{aligned}
		\d \mathbf{x}(t) =& \big(\mathbf{A}(t)\mathbf{x}(t) + \mathbf{B}(t)\mathbf{u}(t)\big)\d t + \sum_{i=1}^{N} \mathbf{D}_i(t) \mathbf{u}(t)\d W_i\big(L_i\big((t - a)^+\big)\big), \\
		\mathbf{x}(0) =& \mathbf{x_0},
	\end{aligned}\right.
\end{align}
where
\begin{align*}
	\mathbf{A} =& \begin{pmatrix}
		A + \frac{F}{N} & \frac{F}{N} & \cdots & \frac{F}{N} \\
		\frac{F}{N} & A + \frac{F}{N} & \cdots & \frac{F}{N} \\
		\vdots & \vdots & \ddots & \vdots \\
		\frac{F}{N} & \frac{F}{N} & \cdots & A + \frac{F}{N}
	\end{pmatrix}, \quad \mathbf{B} = \begin{pmatrix}
		B & 0 & \cdots & 0 \\
		0 & B & \cdots & 0 \\
		\vdots & \vdots & \ddots & \vdots \\
		0 & 0 & \cdots & B
	\end{pmatrix}, \quad \mathbf{x_0} = \begin{pmatrix}
		x_0 \\ x_0\\
		\vdots \\
		x_0
	\end{pmatrix},\\
	\mathbf{D}_i =& \quad \bordermatrix{%
		& 1       & \cdots & i-1 & i & i+1     &\cdots    &N\cr
		1&0 & \cdots & 0 & 0 & 0 & \cdots & 0 \cr
		\vdots &\vdots & \ddots & \vdots & \vdots & \vdots & \ddots & \vdots \cr
		i-1&0 & \cdots & 0 & 0 & 0 & \cdots & 0 \cr
		i&0 & \cdots & 0 & D & 0 & \cdots & 0 \cr
		i+1&0 & \cdots & 0 & 0 & 0 & \cdots & 0 \cr
		\vdots &\vdots & \ddots & \vdots & \vdots & \vdots & \ddots & \vdots \cr
		N&0 & \cdots & 0 & 0 & 0 & \cdots & 0}. \\
\end{align*}
Similarly, the social cost functional can be expressed as follows:
\begin{align*}
	\mathcal J_{\mathrm{soc}}^{(N)}(\mathbf u(\cdot)) = \frac{1}{2} \mathbb{E}\bigg\{ \int_0^T &\Big[ \big\langle \mathbf{Q}_1(t)\mathbf{x}(t), \mathbf{x}(t) \big\rangle + \big\langle \mathbf{R}_1(t)\mathbf{u}(t), \mathbf{u}(t) \big\rangle \Big] \d t\\
	&+\sum_{i=1}^{N}\int_0^T \big\langle \mathbf{R}_2^i(t)\mathbf{u}(t), \mathbf{u}(t) \big\rangle \d L_i\big((t - a)^+\big)+\big\langle\mathbf{G}\mathbf{x}(T),\mathbf{x}(T)\big\rangle\bigg\},
\end{align*}
where
\begin{align*}
	\mathbf{Q}_1 =& \begin{pmatrix}
		Q + \frac{1}{N} \mathcal{H}(H, Q) & \frac{1}{N} \mathcal{H}(H, Q) & \cdots & \frac{1}{N} \mathcal{H}(H, Q) \\
		\frac{1}{N} \mathcal{H}(H, Q) & Q + \frac{1}{N} \mathcal{H}(H, Q) & \cdots & \frac{1}{N} \mathcal{H}(H, Q) \\
		\vdots & \vdots & \ddots & \vdots \\
		\frac{1}{N} \mathcal{H}(H, Q) & \frac{1}{N} \mathcal{H}(H, Q) & \cdots & Q + \frac{1}{N} \mathcal{H}(H, Q)
	\end{pmatrix},\ \mathbf{R}_1 = \begin{pmatrix}
		R_1 & 0 & \cdots & 0 \\
		0 & R_1 & \cdots & 0 \\
		\vdots & \vdots & \ddots & \vdots \\
		0 & 0 & \cdots & R_1
	\end{pmatrix},\\
	\mathbf{R}_2^i = & \quad\bordermatrix{%
		& 1       & \cdots & i-1 & i & i+1     &\cdots    &N\cr
		1&0 & \cdots & 0 & 0 & 0 & \cdots & 0 \cr
		\vdots &\vdots & \ddots & \vdots & \vdots & \vdots & \ddots & \vdots \cr
		i-1&0 & \cdots & 0 & 0 & 0 & \cdots & 0 \cr
		i&0 & \cdots & 0 & R_2 & 0 & \cdots & 0 \cr
		i+1&0 & \cdots & 0 & 0 & 0 & \cdots & 0 \cr
		\vdots &\vdots & \ddots & \vdots & \vdots & \vdots & \ddots & \vdots \cr
		N&0 & \cdots & 0 & 0 & 0 & \cdots & 0}. \\
	\mathbf{G} = &\begin{pmatrix}
		G + \frac{1}{N} \mathcal{H}(\Gamma, G) & \frac{1}{N} \mathcal{H}(\Gamma, G) & \cdots & \frac{1}{N} \mathcal{H}(\Gamma, G) \\
		\frac{1}{N} \mathcal{H}(\Gamma, G) & G + \frac{1}{N} \mathcal{H}(\Gamma, G) & \cdots & \frac{1}{N} \mathcal{H}(\Gamma, G) \\
		\vdots & \vdots & \ddots & \vdots \\
		\frac{1}{N} \mathcal{H}(\Gamma, G) & \frac{1}{N} \mathcal{H}(\Gamma, G) & \cdots & G + \frac{1}{N} \mathcal{H}(\Gamma, G)
	\end{pmatrix}.
\end{align*}		
		
We define the following operators:
\begin{align}\label{operators}
	\left\{\begin{aligned}&\mathcal L(\mathbf{u}(\cdot))(\cdot) := \Phi(\cdot) \Bigg\{\int_0^\cdot \Phi(s)^{-1} \mathbf{B}(s) \mathbf{u}(s)\d s + \sum_{i=1}^N \int_0^\cdot \Phi(s)^{-1} \mathbf{D}_i(s) \mathbf{u}(s) \d W_i\big(L_i\big((s - a)^+\big)\big) \Bigg\}, \\
		&\widetilde{\mathcal L}(\mathbf{u}(\cdot)) := \mathcal L(\mathbf{u}(\cdot))(T), \quad \mathcal S(\mathbf{x_0})(\cdot) := \Phi(\cdot)\mathbf{x_0}, \quad \widetilde{\mathcal S}(\mathbf{x_0}) := \mathcal S(\mathbf{x_0})(T),\end{aligned}\right.
\end{align}
Here, $\Phi(t)$ is the matrix-valued process satisfying
$$
\mathrm d\Phi(t)=\mathbf A(t)\Phi(t)\,\mathrm dt,
\qquad \Phi(0)=I.
$$
Then, the state process $\mathbf{x}(\cdot)$ solving \eqref{team function} admits the following representation:
\begin{align}\label{represent x with operators}
	\left\{
	\begin{aligned}
		\mathbf{x}(\cdot)
		&=\mathcal L(\mathbf{u}(\cdot))(\cdot)
		+\mathcal S(\mathbf{x}_0)(\cdot),\\
		\mathbf{x}(T)
		&=\widetilde{\mathcal L}(\mathbf{u}(\cdot))
		+\widetilde{\mathcal S}(\mathbf{x}_0).
	\end{aligned}
	\right.
\end{align}
Note that the operators $
\mathcal L:\widetilde{\mathcal U}_a^c
\rightarrow L_{\mathbb F}^2(0,T;\mathbb R^{nN})
$ and $
\widetilde{\mathcal L}:\widetilde{\mathcal U}_a^c
\rightarrow L_{\mathcal F_T^a}^2(\Omega;\mathbb R^{nN})
$ defined in \eqref{operators} are bounded and linear. Thus, there exist bounded linear adjoint operators
$
\mathcal L^*:L_{\mathbb F}^2(0,T;\mathbb R^{nN})
\rightarrow\widetilde{\mathcal U}_a^c
$
and
$
\widetilde{\mathcal L}^*:L_{\mathcal F_T^a}^2(\Omega;\mathbb R^{nN})
\rightarrow\widetilde{\mathcal U}_a^c,
$
such that, for any $\mathbf u(\cdot)\in\widetilde{\mathcal U}_a^c$, $\xi(\cdot)\in L_{\mathbb F}^2(0,T;\mathbb R^{nN})$, and $\eta\in L_{\mathcal F_T^a}^2(\Omega;\mathbb R^{nN})$, the following identities hold:
\begin{align*}
	\left\{\begin{aligned}
		& \mathbb{E} \int_{0}^{T} \big\langle \mathcal L(\mathbf{u}(\cdot))(t), \xi(t) \big\rangle \d t 
		= \mathbb{E} \int_{0}^{T} \big\langle \mathbf{u}(t), \mathcal L^* (\xi(\cdot))(t) \big\rangle \d t, \\
		& \mathbb{E} \big\langle \widetilde{\mathcal L}(\mathbf{u}(\cdot)), \eta \big\rangle 
		= \mathbb{E} \int_{0}^{T} \big\langle \mathbf{u}(t), \widetilde{\mathcal L}^*( \eta)(t) \big\rangle \d t. 
	\end{aligned}\right.
\end{align*}
For ease of presentation, we defer the explicit representations of the adjoint operators $\mathcal L^*$ and $\widetilde{\mathcal L}^*$ to Appendix \ref{A2}.
Therefore, the social cost functional can be rewritten as follows:
\begin{align}\label{quadratic representation}
	\mathcal J_{\mathrm{soc}}^{(N)}(\mathbf u(\cdot)) = \frac{1}{2} \Big[\big\langle M_2\mathbf{u}(\cdot), \mathbf{u}(\cdot) \big\rangle + 2\big\langle M_1(\mathbf{x_0}), \mathbf{u}(\cdot) \big\rangle+  M_0(\mathbf{x_0})\Big],
\end{align}
where
\begin{align*}
	\left\{\begin{aligned}
		& M_2=\mathcal L^*\mathbf{Q}_1\mathcal L+\mathbf{R}_1+\kappa^{-1}\sum_{i=1}^{N}\mathbf{R}_2^i\mathbf{1}_{\{\widetilde{R}_i^a(t)=0\}}+\widetilde{\mathcal L}^*\mathbf{G}\widetilde{\mathcal L}, \\
		& M_1(\mathbf{x_0})=\mathcal L^*\mathbf{Q}_1\mathcal S(\mathbf{x_0})(\cdot)+\widetilde{\mathcal L}^*\mathbf{G}\widetilde{\mathcal S}(\mathbf{x_0}), \\
		& M_0(\mathbf{x_0})=\big\langle \mathbf{Q}_1\mathcal S(\mathbf{x_0})(\cdot), \mathcal S(\mathbf{x_0})(\cdot) \big\rangle+\langle\mathbf{G}\widetilde{\mathcal S}(\mathbf{x_0}),\widetilde{\mathcal S}(\mathbf{x_0})\rangle.
	\end{aligned}\right.
\end{align*}
Here, the inner products are understood in their respective spaces. 
Thus, the social cost functional $\mathcal J_{\mathrm{soc}}^{(N)}$ is represented as a quadratic functional on the Hilbert space $\widetilde{\mathcal U}_a^c$. Moreover, it is straightforward to verify that $M_2$ is a bounded, self-adjoint, positive-definite linear operator.		
		
We now prove the asymptotic optimality of $(\tilde{u}_1,\ldots,\tilde{u}_N)$. Since our goal is to establish that the social cost achieved by this decentralized strategy profile is asymptotically optimal, it suffices to consider admissible strategy profiles whose social costs do not exceed that of $(\tilde{u}_1,\ldots,\tilde{u}_N)$. That is, we only need to consider $\mathcal{J}_{\rm soc}^{(N)}(u_1,\ldots,u_N)\leq\mathcal{J}_{\rm soc}^{(N)}(\tilde{u}_1,\ldots,\tilde{u}_N)$. It is easy to check that $\mathcal{J}_{\rm soc}^{(N)}(\tilde{u}_1, \dots, \tilde{u}_N) \leq LN$, which yields
\begin{align}\label{uibound}
	\sum_{i=1}^N \mathbb{E} \int_0^T |u_i|^2 dt \leq \mathcal{J}_{\rm soc}^{(N)}(u_1, \dots, u_N) \leq \mathcal{J}_{\rm soc}^{(N)}(\tilde{u}_1, \dots, \tilde{u}_N) \leq LN.
\end{align}

\begin{theorem}
	Under Assumptions (H1) and (H2), the decentralized strategy profile $(\tilde{u}_1,\ldots,\tilde{u}_N)$ defined in \eqref{optimal strategy} is $\left( \frac{1}{\sqrt{N}} \right)$-social optimal for Problem \ref{centralized problem}.
\end{theorem}
\proof
Let $\widetilde{\mathbf u}=(\tilde{u}_1^\top,\ldots,\tilde{u}_N^\top)^\top$ denote the decentralized optimal strategy for the team, and let $\mathbf u=(u_1^\top,\ldots,u_N^\top)^\top$ be an alternative admissible team strategy. Define $\delta\mathbf u:=\mathbf u-\widetilde{\mathbf u}$. By the quadratic representation in \eqref{quadratic representation}, we have
$$
\begin{aligned}
	2\mathcal{J}_{\mathrm{soc}}^{(N)}(\widetilde{\mathbf u}+\delta\mathbf u)
	&=\langle M_2(\widetilde{\mathbf u}+\delta\mathbf u),\widetilde{\mathbf u}+\delta\mathbf u\rangle+2\langle M_1(\mathbf{x}_0),\widetilde{\mathbf u}+\delta\mathbf u\rangle
	+M_0(\mathbf{x}_0)\\
	&=2\mathcal{J}_{\mathrm{soc}}^{(N)}(\widetilde{\mathbf u})
	+2\langle M_2(\widetilde{\mathbf u})+M_1(\mathbf{x}_0),\delta\mathbf u\rangle
	+\langle M_2(\delta\mathbf u),\delta\mathbf u\rangle.
\end{aligned}
$$
Here, we have used the self-adjointness of $M_2$. Moreover, $M_2(\widetilde{\mathbf u})+M_1(\mathbf{x}_0)$ is the Riesz representation of the Fréchet derivative of $\mathcal{J}_{\mathrm{soc}}^{(N)}$ at $\widetilde{\mathbf u}$.

By Step 1, we have
\begin{align*}
	&\left\langle\big[M_2(\widetilde{\mathbf u})+M_1(\mathbf x_0)\big]_i,\delta u_i\right\rangle\\
	=&\mathbb E\bigg\{\int_0^T\Big[\big\langle Q\tilde l_i,\delta l_i\big\rangle+\big\langle \Xi, \delta l_i\big\rangle+\big\langle R_1\tilde u_i,\delta u_i\big\rangle\Big] \d t+\int_0^T\big\langle R_2\tilde u_i,\delta u_i\big\rangle \d L_i\big((t - a)^+\big)\\
	&\quad+\big\langle G\tilde l_i(T),\delta l_i(T)\big\rangle+\big\langle \Lambda, \delta l_i(T)\big\rangle\bigg\}+\sum_{l=1}^{6}\varepsilon_l.
\end{align*}
Since $\tilde u_i$ is an optimal control for the auxiliary control problem, for any $u_i\in \mathcal{U}_a^{i,d}$, we have
\begin{align*}
	&\mathbb E\bigg\{\int_0^T\Big[\big\langle Q\tilde l_i,\delta l_i\big\rangle+\big\langle \Xi, \delta l_i\big\rangle+\big\langle R_1\tilde u_i,\delta u_i\big\rangle\Big] \d t+\int_0^T\big\langle R_2\tilde u_i,\delta u_i\big\rangle \d L_i\big((t - a)^+\big)\\
	&\quad+\big\langle G\tilde l_i(T),\delta l_i(T)\big\rangle+\big\langle \Lambda, \delta l_i(T)\big\rangle\bigg\}\geq 0.
\end{align*}
Otherwise, there exists $u_i\in \mathcal{U}_a^{i,d}$ such that
\begin{align*}
	&\mathbb E\bigg\{\int_0^T\Big[\big\langle Q\tilde l_i,\delta l_i\big\rangle+\big\langle \Xi, \delta l_i\big\rangle+\big\langle R_1\tilde u_i,\delta u_i\big\rangle\Big] \d t+\int_0^T\big\langle R_2\tilde u_i,\delta u_i\big\rangle \d L_i\big((t - a)^+\big)\\
	&\quad+\big\langle G\tilde l_i(T),\delta l_i(T)\big\rangle+\big\langle \Lambda, \delta l_i(T)\big\rangle\bigg\} < 0.
\end{align*}
Define $u_i^\rho=(1-\rho)\tilde{u}_i + \rho u_i$ for $0 < \rho < 1$. By the convexity of $\mathcal U_a^{i,d}$, we have $u_i\in \mathcal{U}_a^{i,d}$. The strict negativity of the first variation implies that, for sufficiently small $\rho>0$, $\mathcal J_i(u_i^\rho)<\mathcal J_i(\tilde u_i)$, which contradicts the optimality of $\tilde u_i$.		
		
For $\varepsilon_l, 1\leq l\leq 6$, it follows from Lemmas \ref{tilde xi li}–\ref{tilde check xi-li} that $\sum_{i=1}^N\sum_{l=1}^{6} \varepsilon_l = O\left(\sqrt{N}\right)$. 			
Then, we have
\begin{align*}
	\mathcal{J}_{\text{soc}}^{(N)}(\mathbf u)
	= &\mathcal{J}_{\text{soc}}^{(N)}(\widetilde{\mathbf u}) + \sum_{i=1}^N\mathbb E\bigg\{\int_0^T\Big[\big\langle Q\tilde l_i,\delta l_i\big\rangle+\big\langle \Xi, \delta l_i\big\rangle+\big\langle R_1\tilde u_i,\delta u_i\big\rangle\Big] \d t\\
	&+\int_0^T\big\langle R_2\tilde u_i,\delta u_i\big\rangle \d L_i\big((t - a)^+\big)+\big\langle G\tilde l_i(T),\delta l_i(T)\big\rangle+\big\langle \Lambda, \delta l_i(T)\big\rangle\bigg\}\\
	&+ \frac{1}{2}\langle M_2(\delta \mathbf u), \delta \mathbf u \rangle + \sum_{i=1}^N \sum_{l=1}^{6} \varepsilon_l \\
	\geq &\mathcal{J}_{\text{soc}}^{(N)}(\widetilde{\mathbf u})+O\left(\sqrt{N}\right).
\end{align*}
This completes the proof that the decentralized strategy profile $(\tilde{u}_1,\ldots,\tilde{u}_N)$ is $\left( \frac{1}{\sqrt{N}} \right)$-social optimal.		
\qed

\newpage
\section*{Appendix}
\setcounter{section}{0}
\renewcommand{\thesubsection}{A.\arabic{subsection}}

\subsection{Proofs of Lemma \ref{lemma1} and \ref{lemma2}}\label{A1}

\noindent\textbf{Proof of Lemma \ref{lemma1}:} 
For any given $\big(Y(\cdot), Z(\cdot)\big)\in \mathcal{M}_{\widetilde{\mathbb H}}^2[0, T]$ and $x(\cdot)\in L^2_{\mathbb{H}}(0, T; \mathbb{R}^n)$, by Lemma 3.19 in \cite{PR2014}, for each fixed $\omega\in \Omega$, the following equation admits a unique solution $X(\cdot, \omega)\in C([0, T]; \mathbb{R}^n)$,
\begin{align}\label{monotonicity SDE}
	\left\{\begin{aligned}
		\d X=&b\big(t, X, \mathbb{E}x, \mathbb{E}\big[Y|\mathcal{H}_t^{a}\big], \mathbb{E}Y\big)\d t+\delta\big(t, \mathbb{E}\big[Z|\mathcal{H}_t^{a}\big], \mathbb{E}Z\big)\d L\big((t - a)^+\big)\\
		&+\sigma\big(t, x, \mathbb{E}x, \mathbb{E}\big[Y|\mathcal{H}_t^{a}\big], \mathbb{E}Y, \mathbb{E}\big[Z|\mathcal{H}_t^{a}\big], \mathbb{E}Z\big)\d W\big(L\big((t - a)^+\big)\big),\\
		X(0)=&x_0.
	\end{aligned}\right.
\end{align}
Moreover, $X(\cdot,\omega)$ is the limit of $X^\varepsilon(\cdot,\omega)$ in $C([0, T]; \mathbb{R}^n)$, where $X^\varepsilon(\cdot,\omega)$ satisfies the following equation:
\begin{align}\label{approximation equation}
	\left\{\begin{aligned}
		\d X^{\varepsilon}=&b^{\varepsilon}\big(t, X^{\varepsilon}, \mathbb{E}x, \mathbb{E}\big[Y|\mathcal{H}_t^{a}\big], \mathbb{E}Y\big)\d t+\delta\big(t, \mathbb{E}\big[Z|\mathcal{H}_t^{a}\big], \mathbb{E}Z\big)\d L\big((t - a)^+\big)\\
		&+\sigma\big(t, x, \mathbb{E}x, \mathbb{E}\big[Y|\mathcal{H}_t^{a}\big], \mathbb{E}Y, \mathbb{E}\big[Z|\mathcal{H}_t^{a}\big], \mathbb{E}Z\big)\d W\big(L\big((t - a)^+\big)\big),\\
		X^{\varepsilon}(0)=&x_0,
	\end{aligned}\right.
\end{align}
where $b^\varepsilon$ is defined by
\begin{align*}
	\begin{aligned}
		&b^\varepsilon(t,\xi,\hat x,\tilde y,\hat y)
		=\int_{\bar B(0,1)} b(t,\xi-\varepsilon u,\hat x,\tilde y,\hat y)\mathbf{1}_{[0,1]}\big(\varepsilon|b(t,\xi-\varepsilon u,\hat x,\tilde y,\hat y)|\big)\rho(u)\d u, \quad 0 < \varepsilon \le 1,
	\end{aligned}
\end{align*}
with $\rho\in C^\infty(\mathbb R^n;\mathbb R_+)$ satisfying $\rho(x) = 0$ if $|x| \ge 1$ and $\int_{\mathbb{R}^n} \rho(x)\d x = 1$.
For each fixed $0 < \varepsilon \le 1$, $b^\varepsilon$ is Lipschitz continuous with respect to $\xi$. 
Therefore, \eqref{approximation equation} admits a unique solution $X^{\varepsilon}(\cdot)\in L^2_{\mathbb{H}}(0, T; \mathbb{R}^n)$.
Since
$$
\lim_{\varepsilon\to0}\sup_{t\in[0,T]}|X(t,\omega)-X^\varepsilon(t,\omega)|=0,\quad a.s.,
$$
and each $X^\varepsilon$ is $\mathbb H$-progressively measurable, it follows that $X$ is also $\mathbb H$-progressively measurable. Moreover, we can check that $\mathbb E\left[\sup_{t\in[0,T]}|X(t)|^2\right]<\infty$. Therefore, $X(\cdot)\in L^2_{\mathbb H}(0,T;\mathbb R^n)$.

Now we can define a mapping
$\mathcal I_1:L_{\mathbb H}^2(0,T;\mathbb R^n)\rightarrow L_{\mathbb H}^2(0,T;\mathbb R^n), x\mapsto X$, where $X$ is the unique solution of \eqref{monotonicity SDE}. It remains to show that $\mathcal I_1$ is a contraction with respect to the equivalent norm $\|X\|_\beta:=\left(\mathbb E\int_0^T e^{-\beta t}|X(t)|^2dt\right)^{1/2}$.
Let $x,x'\in L_{\mathbb H}^2(0,T;\mathbb R^n)$, and $X=\mathcal I_1(x)$ and $X'=\mathcal I_1(x')$. Applying Itô's formula to $e^{-\beta t}|X(t)-X'(t)|^2$ and taking expectations, by Lemma \ref{measure}, we obtain
\begin{align*}
	&\mathbb E e^{-\beta T}|X(T)-X'(T)|^2+\beta \mathbb E\int_{0}^{T}e^{-\beta t}|X-X'|^2\d t\\
	=&2\mathbb E\int_{0}^{T}e^{-\beta t}\Big\langle X-X', b\big(t, X, \mathbb{E}x, \mathbb{E}\big[Y|\mathcal{H}_t^{a}\big], \mathbb{E}Y\big)-b\big(t, X', \mathbb{E}x', \mathbb{E}\big[Y|\mathcal{H}_t^{a}\big], \mathbb{E}Y\big)\Big\rangle\d t\\
	&+\mathbb E\int_{0}^{T}e^{-\beta t}\Big|\sigma\big(t, x, \mathbb{E}x, \mathbb{E}\big[Y|\mathcal{H}_t^{a}\big], \mathbb{E}Y, \mathbb{E}\big[Z|\mathcal{H}_t^{a}\big], \mathbb{E}Z\big)\\
	& - \sigma\big(t, x', \mathbb{E}x', \mathbb{E}\big[Y|\mathcal{H}_t^{a}\big], \mathbb{E}Y, \mathbb{E}\big[Z|\mathcal{H}_t^{a}\big], \mathbb{E}Z\big)\Big|^2\d L\big((t - a)^+\big)\\
	\leq&2\mathbb E\int_{0}^{T}e^{-\beta t}\Big(\lambda_1|X-X'|^2+k_1|X-X'||\mathbb{E}x-\mathbb{E}x'|\Big)\d t\\
	&+\mathbb E\int_{0}^{T}e^{-\beta t}\Big(k_6^2|x-x'|^2+k_7^2|\mathbb{E}x-\mathbb{E}x'|^2\Big)\d L\big((t - a)^+\big)\\
	\leq&\mathbb E\int_{0}^{T}e^{-\beta t}\Big((1+2\lambda_1)|X-X'|^2+(k_1^2+\kappa^{-1}k_6^2+\kappa^{-1}k_7^2)|x-x'|^2\Big)\d t,
\end{align*}
Choosing $\beta>0$ sufficiently large such that $\beta\geq 1+2\lambda_1+2\left(k_1^2+\kappa^{-1}k_6^2+\kappa^{-1}k_7^2\right)$,
we obtain
$$
\|\mathcal I_1(x)-\mathcal I_1(x')\|_\beta^2 \leq \frac12\|x-x'\|_\beta^2.
$$
Thus, the forward equation in \eqref{general FBSDE} admits a unique solution $X(\cdot)\in L^2_{\mathbb{H}}(0, T; \mathbb{R}^n)$.		
		
Define $\hat X(t):=X_1(t)-X_2(t), \quad \hat Y(t):=Y_1(t)-Y_2(t), \quad \hat Z(t):=Z_1(t)-Z_2(t)$, 
\begin{align*}
	\hat b(t):=&b\big(t, X_1, \mathbb{E}X_1, \mathbb{E}\big[Y_1|\mathcal{H}_t^{a}\big], \mathbb{E}Y_1\big)-b\big(t, X_2, \mathbb{E}X_2, \mathbb{E}\big[Y_2|\mathcal{H}_t^{a}\big], \mathbb{E}Y_2\big),\\
	\hat \delta(t):=&\delta\big(t, \mathbb{E}\big[Z_1|\mathcal{H}_t^{a}\big], \mathbb{E}Z_1\big)-\delta\big(t, \mathbb{E}\big[Z_2\mathcal{H}_t^{a}\big], \mathbb{E}Z_2\big),\\
	\hat \sigma(t):=&\sigma\big(t, X_1, \mathbb{E}X_1, \mathbb{E}\big[Y_1|\mathcal{H}_t^{a}\big], \mathbb{E}Y_1, \mathbb{E}\big[Z_1|\mathcal{H}_t^{a}\big], \mathbb{E}Z_1\big)\\
	&-\sigma\big(t, X_2, \mathbb{E}X_2, \mathbb{E}\big[Y_2|\mathcal{H}_t^{a}\big], \mathbb{E}Y_2, \mathbb{E}\big[Z_2|\mathcal{H}_t^{a}\big], \mathbb{E}Z_2\big).
\end{align*}
It follows from It\^o's formula that		
\begin{align*}
	&e^{-\lambda t}\mathbb E|\hat X(t)|^2+\lambda\mathbb E\int_{0}^{t}e^{-\lambda s}|\hat X|^2\d s\\
	=&2\mathbb E\int_{0}^{t}e^{-\lambda s}\big\langle\hat X,\hat b(s)\big\rangle\d s
	+2\mathbb E\int_{0}^{t}e^{-\lambda s}\big\langle\hat X,\hat \delta(s)\big\rangle\d L\big((s - a)^+\big)+\mathbb E\int_{0}^{t}e^{-\lambda s}\big|\hat \sigma(s)\big|^2\d L\big((s - a)^+\big)\\
	\leq&2\lambda_1\mathbb E\int_{0}^{t}e^{-\lambda s}|\hat X|^2\d s
	+2\mathbb E\int_{0}^{t}e^{-\lambda s}\left(k_1|\hat X||\mathbb E\hat X|+k_2\mathbb{E}\big[|\hat X||\hat Y|\big|\mathcal{H}_s^{a}\big]+k_3|\hat X||\mathbb E\hat Y|\right)\d s\\
	&+2\mathbb E\int_{0}^{t}e^{-\lambda s}\left(k_4\mathbb{E}\big[|\hat X||\hat Z|\big|\mathcal{H}_s^{a}\big]+k_5|\hat X|\mathbb E|\hat Z|\right)\d L\big((s - a)^+\big)\\
	&+2\kappa^{-1}\mathbb E\int_{0}^{t}e^{-\lambda s}\left(k_6^2|\hat X|^2+k_7^2\mathbb E|\hat X|^2+k_8^2\mathbb{E}\big[|\hat Y|^2\big|\mathcal{H}_s^{a}\big]+k_9^2\mathbb{E}|\hat Y|^2\right)\d s\\
	&+2\mathbb E\int_{0}^{t}e^{-\lambda s}\left(k_{10}^2\mathbb{E}\big[|\hat Z|^2\big|\mathcal{H}_s^{a}\big]+k_{11}^2\mathbb{E}|\hat Z|^2\right)\d L\big((s - a)^+\big)\\
	\leq&\left(2\lambda_1+2k_1+2K_1^{-1}+2\kappa^{-1}(K_2^{-1}+k_6^2+k_7^2)\right)\mathbb E\int_{0}^{t}e^{-\lambda s}|\hat X|^2\d s\\
	&+\left(K_1k_2^2+K_1k_3^3+2\kappa^{-1}k_8^2+2\kappa^{-1}k_9^2\right)\mathbb E\int_{0}^{t}e^{-\lambda s}|\hat Y|^2\d s\\
	&+\left(K_2k_4^2+K_2k_5^2+2\kappa^{-1}k_{10}^2+2\kappa^{-1}k_{11}^2\right)\mathbb E\int_{0}^{t}e^{-\lambda s}|\hat Z|^2\d L\big((s - a)^+\big).
\end{align*}
Consequently, we have
\begin{align}\label{FBSDE-M1-3}
	&e^{-\lambda t}\mathbb E|\hat X(t)|^2+\bar\lambda_1\mathbb E
	\int_{0}^{t}e^{-\lambda s}|\hat X|^2\d s\nonumber\\
	\leq&\left(K_1k_2^2+K_1k_3^2+2\kappa^{-1}k_8^2+2\kappa^{-1}k_9^2\right)\mathbb E\int_{0}^{t}e^{-\lambda s}|\hat Y|^2\d s\nonumber\\
	&+\left(K_2k_4^2+K_2k_5^2+2\kappa^{-1}k_{10}^2+2\kappa^{-1}k_{11}^2\right)\mathbb E\int_{0}^{t}e^{-\lambda s}|\hat Z|^2\d L\big((s - a)^+\big).
\end{align}
Proceeding similarly for $e^{-\overline{\lambda}_1(t-s)}e^{-\lambda s}|X_1(s) - X_2(s)|^2, s \in [0, t]$, we have
\begin{align}\label{FBSDE-M1-4}
	e^{-\lambda t}\mathbb E|\hat X(t)|^2
	\leq&\left(K_1k_2^2+K_1k_3^2+2\kappa^{-1}k_8^2+2\kappa^{-1}k_9^2\right)\mathbb E\int_{0}^{t}e^{-\overline{\lambda}_1(t-s)}e^{-\lambda s}|\hat Y|^2\d s\nonumber\\
	&+\left(K_2k_4^2+K_2k_5^2+2\kappa^{-1}k_{10}^2+2\kappa^{-1}k_{11}^2\right)\mathbb E\int_{0}^{t}e^{-\overline{\lambda}_1(t-s)}e^{-\lambda s}|\hat Z|^2\d L\big((s - a)^+\big).
\end{align}
Integrating both sides of \eqref{FBSDE-M1-4} over $[0,T]$ and using the inequality $\frac{1-e^{-\overline{\lambda}_1(T-s)}}{\overline{\lambda}_1} \leq \frac{1-e^{-\overline{\lambda}_1 T}}{\overline{\lambda}_1}$ for all $s \in [0,T]$, we have
\begin{align*}
	&\int_{0}^{T}e^{-\lambda t}\mathbb E|\hat X(t)|^2\d t\nonumber\\
	\leq&\left(K_1k_2^2+K_1k_3^2+2\kappa^{-1}k_8^2+2\kappa^{-1}k_9^2\right)\int_{0}^{T}\mathbb E\int_{0}^{t}e^{-\overline{\lambda}_1(t-s)}e^{-\lambda s}|\hat Y(s)|^2\d s\d t\\
	&+\left(K_2k_4^2+K_2k_5^2+2\kappa^{-1}k_{10}^2+2\kappa^{-1}k_{11}^2\right)\int_{0}^{T}\mathbb E\int_{0}^{t}e^{-\overline{\lambda}_1(t-s)}e^{-\lambda s}|\hat Z(s)|^2\kappa^{-1}\mathbf{1}_{\{\widetilde{R}^a(s)=0\}}\d s\d t\\
	=&\left(K_1k_2^2+K_1k_3^2+2\kappa^{-1}k_8^2+2\kappa^{-1}k_9^2\right)\mathbb E\int_{0}^{T}e^{-\lambda s}|\hat Y(s)|^2\int_{s}^{T}e^{-\overline{\lambda}_1(t-s)}\d t\d s\\
	&+\left(K_2k_4^2+K_2k_5^2+2\kappa^{-1}k_{10}^2+2\kappa^{-1}k_{11}^2\right)\mathbb E\int_{0}^{T}e^{-\lambda s}|\hat Z(s)|^2\kappa^{-1}\mathbf{1}_{\{\widetilde{R}_i^a(s)=0\}}\int_{s}^{T}e^{-\overline{\lambda}_1(t-s)}\d t\d s\\
	\leq&\frac{1-e^{-\overline{\lambda}_1 T}}{\overline{\lambda}_1}\left[\left(K_1k_2^2+K_1k_3^2+2\kappa^{-1}k_8^2+2\kappa^{-1}k_9^2\right)\mathbb E\int_{0}^{T}e^{-\lambda s}|\hat Y(s)|^2\d s\right.\\
	&\left.\qquad\qquad\qquad+\left(K_2k_4^2+K_2k_5^2+2\kappa^{-1}k_{10}^2+2\kappa^{-1}k_{11}^2\right)\mathbb E\int_{0}^{T}e^{-\lambda s}|\hat Z(s)|^2\d L((s-a)^+)\right].
\end{align*}
When $\overline{\lambda}_1 > 0$, we can directly obtain \eqref{FBSDE-SDE-2} by setting $t=T$ in \eqref{FBSDE-M1-3}. \qed

\noindent\textbf{Proof of Lemma \ref{lemma2}:} 
For any given $X(\cdot)\in L^2_{\mathbb{H}}(0,T;\mathbb{R}^n)$ and $\big(y(\cdot), z(\cdot)\big)\in \mathcal{M}_{\widetilde{\mathbb H}}^2[0, T]$, we first show that the following equation admits a unique solution $\big(Y(\cdot), Z(\cdot)\big)\in \mathcal{M}_{\widetilde{\mathbb H}}^2[0, T]$,
\begin{align}\label{YZ}
	\left\{\begin{aligned}
		\d Y=&-f\big(t, X, \mathbb{E}X, Y, \mathbb{E}y\big)\d t - g\big(t, z, \mathbb{E}z\big)\d L\big((t - a)^+\big) 
		+ Z\d W\big(L\big((t - a)^+\big)\big),\\
		Y(T)=&h\big(X(T), \mathbb{E}X(T)\big).
	\end{aligned}\right.
\end{align}
For notational simplicity, we write $f\big(t, X, \mathbb{E}X, Y, \mathbb{E}y\big)$ as $f(t, Y)$. Let $(\widetilde Y(t), \widetilde Z(t))=(e^{\lambda_2t} Y(t),  e^{\lambda_2t}Z(t))$, 
and define
$$
\widetilde f(t,\eta)=e^{\lambda_2t}f(t,e^{-\lambda_2t}\eta)-\lambda_2\eta,
\quad
\widetilde g(t,z,\mathbb Ez)=e^{\lambda_2t}g(t,z,\mathbb Ez),
$$
we see that \eqref{YZ} admits a solution $(Y(t),Z(t))$ if and only if the following equation admits a solution $(\widetilde Y(t), \widetilde Z(t))$:
\begin{align}\label{tidleYZ}
	\left\{\begin{aligned}
		\d\widetilde Y(t)
		=&-\widetilde f(t,\widetilde Y(t))\d t-\widetilde g(t,z,\mathbb Ez)\d L((t-a)^+)+\widetilde Z(t)\d W(L((t-a)^+)),\\
		\widetilde Y(T)
		=&e^{\lambda_2T}h(X(T),\mathbb EX(T)).
	\end{aligned}\right.
\end{align}
Moreover, the monotonicity condition on $f$ implies that
$\langle\widetilde f(t,\eta)-\widetilde f(t,\eta'),\eta-\eta'\rangle\leq 0$.
Therefore, it suffices to establish the existence of a solution to equation \eqref{YZ} for $\lambda_2=0$. 

We proceed in two steps. First, we prove the existence result under the additional boundedness assumption \eqref{addassume}. Then, we remove this additional assumption by means of an approximation argument.

\noindent\textbf{(The bounded case)} We first consider the case where there exists a constant $C>0$ such that, for all $t\in[0,T]$,
\begin{align}\label{addassume}
	\big|h\big(X(T), \mathbb{E}X(T)\big)\big|+|f(t,0)|+|g(t,z,\mathbb Ez)|\leq C, \ a.s.
\end{align}
Note that, for each $(\omega,t)\in\Omega\times[0,T]$, the mapping $y\mapsto -f(t,y)$ is continuous and monotone, and hence maximal monotone by Proposition 6.1 in \cite{PR2014}. Thus, for any $n\geq1$ and $(\omega,t,y)\in\Omega\times[0,T]\times\mathbb{R}^m$, there exists a unique $J_n(t,y)\in\mathbb{R}^m$ satisfying $J_n - \frac{1}{n}f(t,J_n) = y$. The Yosida approximation of $f$ is then defined by
\begin{align}\label{yosida}
	f_n(t,y) := n \big(J_n(t,y)-y\big) = f(t,J_n(t,y)).
\end{align}
The functions $f_n(\cdot,y), J_n(\cdot,y): \Omega\times[0,T]\to \mathbb{R}^m$ are $\mathbb{H}$-progressively measurable for every $y\in \mathbb{R}^m$. From Proposition 6.7 in \cite{PR2014}, we have that for any $y, y_1, y_2 \in \mathbb{R}^m$,
\begin{equation}\label{fn}
	\begin{aligned}
		&\big\langle f_n(t, y_1) - f_n(t, y_2), y_1 - y_2 \big\rangle \le 0,\\
		&|f_n(t,y_1)-f_n(t,y_2)|\leq 2n|y_1-y_2|,\\
		&|f_n(t,y)|\leq |f(t,0)|+k(1+|y|),\\
		&\lim_{n\to\infty}f_n(t,y)=f(t,y).
	\end{aligned}
\end{equation}
By Theorem 4.5 in \cite{ZhangChen2023}, the following equation admits a unique solution $(Y_n , Z_n) \in \mathcal{M}_{\widetilde{\mathbb H}}^2[0, T]$, 
\begin{align*}
	\left\{\begin{aligned}
		\d Y_n=&-f_n\big(t, Y_n\big)\d t - g\big(t, z, \mathbb{E}z\big)\d L\big((t - a)^+\big) 
		+ Z_n\d W\big(L\big((t - a)^+\big)\big),\\
		Y_n(T)=&h\big(X(T), \mathbb{E}X(T)\big).
	\end{aligned}\right.
\end{align*}
It follows from \eqref{addassume}, \eqref{fn} and Lemma \ref{measure} that, for every $t\in[0,T]$, $|Y_n(t)|\leq C, \ a.s.$. Furthermore, combining this estimate with \eqref{yosida}, we have, for any $m,n\geq 1$,
\begin{align*}
	\left\langle Y_m-Y_n, f_m(t,Y_m)-f_n(t,Y_n)\right\rangle
	\leq&-\left\langle\frac1m f_m(t,Y_m)-\frac1n f_n(t,Y_n), f_m(t,Y_m)-f_n(t,Y_n)\right\rangle\\
	\leq& C\left(\frac1m+\frac1n\right).
\end{align*}
Then applying Itô's formula and the Burkholder-Davis-Gundy inequality, we obtain
\begin{align*}
	\mathbb{E}\left[\sup_{t\in[0,T]} \bigl|Y_m(t) - Y_n(t)\bigr|^2
	+ \int_0^T \bigl|Z_m(t) - Z_n(t)\bigr|^2 \d L\big((t - a)^+\big)\right] \leq C\left(\frac{1}{m}+\frac{1}{n}\right).
\end{align*}
Thus, there exists a pair $\big(Y(\cdot), Z(\cdot)\big)\in \mathcal{M}_{\widetilde{\mathbb H}}^2[0, T]$ such that
\begin{align*}
	\mathbb{E}\left[\sup_{t\in[0,T]} \bigl|Y_n(t) - Y(t)\bigr|^2
	+ \int_0^T \bigl|Z_n(t) - Z(t)\bigr|^2 \d L\big((t - a)^+\big)\right] \leq \frac{C}{n}.
\end{align*}
By the dominated convergence theorem and the continuity of $f(t,\cdot)$, we have
\begin{align*}
	\lim_{n\to\infty}\mathbb{E}\left[\int_0^T \bigl|f_n(t, Y_n) - f(t, Y)\bigr|^2 \d t\right] =0.
\end{align*}
Therefore, under assumption \eqref{addassume}, the pair $\big(Y(\cdot),Z(\cdot)\big)\in\mathcal{M}_{\widetilde{\mathbb H}}^2[0,T]$ is a solution to equation \eqref{YZ}.

\noindent\textbf{(The general case)} We now complete the proof without imposing assumption \eqref{addassume}. For each $n\geq 1$, define
\begin{equation*}
	\begin{aligned}
		&\tilde h_n\big(X(T), \mathbb{E}X(T)\big):=h\big(X(T), \mathbb{E}X(T)\big)\mathbf{1}_{[0,n]}\left(\big|h\big(X(T), \mathbb{E}X(T)\big)\big|\right),\\
		&\tilde f_n(t,y):=f(t,y)-f(t,0)\mathbf{1}_{[n,\infty]}\left(\big|f(t,0)\big|\right),\\
		&\tilde g_n(t,z,\mathbb Ez):=g(t,z,\mathbb Ez)\mathbf{1}_{[0,n]}\left(\big|g(t,z,\mathbb Ez)\big|\right).
	\end{aligned}
\end{equation*}
Then the truncated coefficients satisfy \eqref{addassume}:
\begin{align*}
	\big|\tilde h_n\big(X(T), \mathbb{E}X(T)\big)\big|+|\tilde f_n(t,0)|+|\tilde g_n(t,z,\mathbb Ez)|\leq 3n, \ a.s.
\end{align*}
Therefore, the following BSDE admits a solution $(\tilde Y_n , \tilde Z_n) \in \mathcal{M}_{\widetilde{\mathbb H}}^2[0, T]$, 
\begin{align*}
	\left\{\begin{aligned}
		\d \tilde Y_n=&-\tilde f_n\big(t, \tilde Y_n\big)\d t - \tilde g_n\big(t, z, \mathbb{E}z\big)\d L\big((t - a)^+\big) 
		+ \tilde Z_n\d W\big(L\big((t - a)^+\big)\big),\\
		\tilde Y_n(T)=&\tilde h_n\big(X(T), \mathbb{E}X(T)\big).
	\end{aligned}\right.
\end{align*}
For $m\geq n\geq 1$, applying Itô's formula and the Burkholder-Davis-Gundy inequality, we obtain
\begin{align*}
	\begin{aligned}
		&\mathbb E\left[\sup_{t\in[0,T]}|\tilde Y_n(t)-\tilde Y_m(t)|^2
		+\int_0^T|\tilde Z_n(t)-\tilde Z_m(t)|^2\,dL((t-a)^+)\right]\\
		\leq &C\mathbb E\bigg[ \big|h\big(X(T), \mathbb{E}X(T)\big)\big|^2\mathbf{1}_{[n,\infty)}\left(\big|h\big(X(T), \mathbb{E}X(T)\big)\big|\right) + \int_0^T |f(t,0)|^2
		\mathbf 1_{[n,\infty)}(|f(t,0)|)\d t\\
		&+\int_0^T |g(t,z,\mathbb Ez)|^2
		\mathbf 1_{[n,\infty)}(|g(t,z,\mathbb Ez)|)\d L((t-a)^+)\bigg].
	\end{aligned}
\end{align*}
Thus, there exists $\big(Y(\cdot),Z(\cdot)\big)\in\mathcal{M}_{\widetilde{\mathbb H}}^2[0,T]$ such that
\begin{align*}
	\lim_{n\to\infty}\mathbb{E}\left[\sup_{t\in[0,T]} \bigl|\tilde Y_n(t) - Y(t)\bigr|^2
	+ \int_0^T \bigl|\tilde Z_n(t) - Z(t)\bigr|^2 \d L\big((t - a)^+\big)\right]=0.
\end{align*}
By the dominated convergence theorem and Lemma 5.16 in \cite{PR2014}, we have
\begin{align*}
	\lim_{n\to\infty}\mathbb E\left[\sup_{t\in[0,T]}
	\left|\int_0^t\tilde f_n(s,\tilde Y_n(s))\d s-\int_0^t f(s,Y(s))\d s\right|^2\right]=0.
\end{align*}
Therefore, $\big(Y(\cdot),Z(\cdot)\big)\in\mathcal{M}_{\widetilde{\mathbb H}}^2[0,T]$ is a solution to equation \eqref{YZ}. Moreover, the solution satisfies $\mathbb E\left[\sup_{t\in[0,T]}|Y(t)|^2\right]< \infty$.

We next establish the uniqueness of the solution. Suppose that $\big(Y(\cdot),Z(\cdot)\big)\in\mathcal M_{\widetilde{\mathbb H}}^2[0,T]$ and $\big(Y'(\cdot),Z'(\cdot)\big)\in\mathcal M_{\widetilde{\mathbb H}}^2[0,T]$ are two solutions to equation \eqref{YZ}. Define
$\Delta Y(t):=Y(t)-Y'(t)$, $\Delta Z(t):=Z(t)-Z'(t)$,
By the monotonicity condition, we have
\begin{align*}
	\langle \Delta Y(t),f(t,Y) - f(t,Y')\rangle\leq \lambda_2|\Delta Y(t)|^2.
\end{align*}
Moreover, since
$\int_0^t\langle \Delta Y(s),\Delta Z(s)\rangle\d W\big(L((s-a)^+)\big)$
is a square-integrable martingale, applying Itô's formula to $e^{-\lambda t}|\Delta Y(t)|^2$ and taking expectations yield
\begin{align*}
	\mathbb E\bigg[\int_0^T(-\lambda-2\lambda_2)e^{-\lambda t}|\Delta Y(t)|^2\d t + \int_0^T e^{-\lambda t}|\Delta Z(t)|^2\d L((t-a)^+)\bigg]\leq 0.
\end{align*}
Choosing $\lambda<-2\lambda_2$ completes the proof of uniqueness.

Now we can define a mapping
$\mathcal I_2:\mathcal{M}_{\widetilde{\mathbb H}}^2[0, T]\rightarrow \mathcal{M}_{\widetilde{\mathbb H}}^2[0, T], (y,z)\to (Y,Z)$, where $(Y,Z)$ is the unique solution of \eqref{YZ}. 
Let $(y,z), (y',z')\in \mathcal{M}_{\widetilde{\mathbb H}}^2[0, T]$, $(Y,Z)=\mathcal I_2((y,z))$ and $(Y',Z')=\mathcal I_2((y',z'))$. Applying Itô's formula to $e^{\beta t}|Y(t)-Y'(t)|^2$ and taking expectations, by Lemma \ref{measure}, we obtain
\begin{align*}
	&\mathbb E|Y(0)-Y'(0)|^2+\mathbb E\int_{0}^{T}\beta e^{\beta t}|Y-Y'|^2\d t+\mathbb E\int_{0}^{T}e^{\beta t}|Z-Z'|^2\d L\big((t - a)^+\big)\\
	=&\mathbb E\int_{0}^{T}2e^{\beta t}\Big\langle Y-Y', f\big(t, X, \mathbb{E}X, Y, \mathbb{E}y\big)-f\big(t, X, \mathbb{E}X, Y', \mathbb{E}y'\big)\Big\rangle\d t\\
	&+\mathbb E\int_{0}^{T}2e^{\beta t}\Big\langle Y-Y', g\big(t, z, \mathbb{E}z\big)-g\big(t, z', \mathbb{E}z'\big)\Big\rangle\d L\big((t - a)^+\big)\\
	\leq&2\lambda_2\mathbb E\int_{0}^{T}e^{\beta t}|Y-Y'|^2\d t+2k_{14}\mathbb E\int_{0}^{T}e^{\beta t}|Y-Y'||\mathbb{E}y-\mathbb{E}y'|\d t\\
	&+2\mathbb E\int_{0}^{T}e^{\beta t}|Y-Y'|\Big(k_{15}|z-z'|+k_{16}\mathbb{E}\big[|z-z'|\big]\Big)\d L\big((t - a)^+\big)\\
	\leq&\big(1+2\lambda_2+2k_{14}^2+4\kappa^{-1}k_{15}^2+4\kappa^{-1}k_{16}^2\big)\mathbb E\int_{0}^{T}e^{\beta t}|Y-Y'|^2\d t+\frac{1}{2}\mathbb E\int_{0}^{T}e^{\beta t}|y-y'|^2\d t\\
	&+\frac{1}{2}\mathbb E\int_{0}^{T}e^{\beta t}|z-z'|^2\d L\big((t - a)^+\big).
\end{align*}
Choosing $\beta=2+2\lambda_2+2k_{14}^2+4\kappa^{-1}k_{15}^2+4\kappa^{-1}k_{16}^2$, we obtain
\begin{align*}
	&\mathbb E\int_{0}^{T} e^{\beta t}|Y-Y'|^2\d t+\mathbb E\int_{0}^{T}e^{\beta t}|Z-Z'|^2\d L\big((t - a)^+\big)\\
	\leq&\frac{1}{2}\mathbb E\int_{0}^{T} e^{\beta t}|y-y'|^2\d t+\frac{1}{2}\mathbb E\int_{0}^{T}e^{\beta t}|z-z'|^2\d L\big((t - a)^+\big).
\end{align*}
Therefore, $\mathcal I_2$ is a contraction on $\mathcal M_{\widetilde{\mathbb H}}^2[0,T]$. By the Banach fixed-point theorem, the backward equation in \eqref{general FBSDE} admits a unique solution $(Y(\cdot),Z(\cdot))\in\mathcal M_{\widetilde{\mathbb H}}^2[0,T]$.

Define $\hat X(t):=X_1(t)-X_2(t), \quad \hat Y(t):=Y_1(t)-Y_2(t), \quad \hat Z(t):=Z_1(t)-Z_2(t)$,
\begin{align*}
	\hat h(T):=&h\big(X_1(T), \mathbb{E}X_1(T)\big)-h\big(X_2(T), \mathbb{E}X_2(T)\big),\\
	\hat f(t):=&f\big(t, X_1, \mathbb{E}X_1, Y_1, \mathbb{E}Y_1\big)-f\big(t, X_2, \mathbb{E}X_2, Y_2, \mathbb{E}Y_2\big),\\
	\hat g(t):=&g\big(t, Z_1, \mathbb{E}Z_1\big)-g\big(t, Z_2, \mathbb{E}Z_2\big).
\end{align*} 
It follows from It\^o's formula that
\begin{align*}
	&e^{-\lambda t}\mathbb E|\hat{Y}(t)|^2-\lambda \mathbb E\int_{t}^{T}e^{-\lambda s}|\hat Y|^2\d s+\mathbb E\int_{t}^{T}e^{-\lambda s}|\hat Z|^2\d L\big((s - a)^+\big)\\
	=&e^{-\lambda T}\mathbb E|\hat h(T)|^2+2\mathbb E\int_{t}^{T}e^{-\lambda s}\big\langle\hat Y, \hat f(s)\big\rangle\d s+2\mathbb E\int_{t}^{T}e^{-\lambda s}\big\langle\hat Y, \hat g(s)\big\rangle\d L\big((s - a)^+\big)\\
	\leq&\big(k_{17}^2+k_{18}^2\big)e^{-\lambda T}\mathbb E |\hat X(T)|^2 +2\lambda_2\mathbb E\int_{t}^{T}e^{-\lambda s}|\hat Y|^2\d s+2\mathbb E\int_{t}^{T}e^{-\lambda s}|\hat Y|\big(k_{12}|\hat X|+k_{13}|\mathbb E\hat X|+k_{14}|\mathbb E\hat Y|\big)\d s\\
	&+2\mathbb E\int_{t}^{T}e^{-\lambda s}|\hat Y|\big(k_{15}|\hat Z|+k_{16}\mathbb E\hat Z\big) \d L\big((s - a)^+\big)\\
	\leq&\big(k_{17}^2+k_{18}^2\big)e^{-\lambda T}\mathbb E |\hat X(T)|^2 + \big(K_3k_{12}^2+K_3k_{13}^2\big)\mathbb E\int_{t}^{T}e^{-\lambda s}|\hat X|^2\d s\\
	&+\big(2\lambda_2+2k_{14}+2K_3^{-1}+\kappa^{-1}K_4^{-1}(k_{15}+k_{16})^2\big)\mathbb E\int_{t}^{T}e^{-\lambda s}|\hat Y|^2\d s
	+ K_4\mathbb E\int_{t}^{T}e^{-\lambda s}|\hat Z|^2\d L\big((s - a)^+\big).
\end{align*}
Consequently, we have 
\begin{align}\label{FBSDE-M2-3}
	&e^{-\lambda t}\mathbb E|\hat{Y}(t)|^2+\bar{\lambda}_2\mathbb E\int_{t}^{T}e^{-\lambda s}|\hat Y|^2\d s+\big(1-K_4\big)\mathbb E\int_{t}^{T}e^{-\lambda s}|\hat Z|^2\d L\big((s - a)^+\big)\nonumber\\
	\leq&\big(k_{17}^2+k_{18}^2\big)e^{-\lambda T}\mathbb E |\hat X(T)|^2 + K_3\big(k_{12}^2+k_{13}^2\big)\mathbb E\int_{t}^{T}e^{-\lambda s}|\hat X|^2\d s.
\end{align}
Proceeding similarly for $e^{-\overline{\lambda}_2(s-t)}e^{-\lambda s}|Y_1(s) - Y_2(s)|^2, s \in [t,T]$, we have
\begin{align}\label{FBSDE-M2-4}
	&e^{-\lambda t}\mathbb E|\hat{Y}(t)|^2+\big(1-K_4\big)\mathbb E\int_{t}^{T}e^{-\overline{\lambda}_2(s-t)}e^{-\lambda s}|\hat Z|^2\d L\big((s - a)^+\big)\nonumber\\
	\leq&\big(k_{17}^2+k_{18}^2\big)e^{-\overline{\lambda}_2(T-t)}e^{-\lambda T}\mathbb E |\hat X(T)|^2 + K_3\big(k_{12}^2+k_{13}^2\big)\mathbb E\int_{t}^{T}e^{-\overline{\lambda}_2(s-t)}e^{-\lambda s}|\hat X|^2\d s.
\end{align}
Then we choose $K_4$ satisfying $0 < K_4 < 1$. By integrating both sides of \eqref{FBSDE-M2-4} over $[0,T]$ and using the inequality $\frac{1-e^{-\bar{\lambda}_2 s}}{\bar{\lambda}_2} \leq \frac{1-e^{-\bar{\lambda}_2 T}}{\bar{\lambda}_2}$ for all $s \in [0,T]$, we obtain
\begin{align*}
	&\mathbb E\int_{0}^{T}e^{-\lambda t}|\hat{Y}(t)|^2\d t\\
	\leq&\left(k_{17}^2+k_{18}^2\right)\int_{0}^{T}e^{-\overline{\lambda}_2(T-t)}e^{-\lambda T}\mathbb E|\hat{X}(T)|^2\d t
	+K_3\left(k_{12}^2+k_{13}^2\right)\int_{0}^{T}\mathbb E\int_{t}^{T}e^{-\overline{\lambda}_2(s-t)}e^{-\lambda s}|\hat{X}|^2\d s\d t\\
	=&\left(k_{17}^2+k_{18}^2\right)\frac{1-e^{-\bar{\lambda}_2 T}}{\bar{\lambda}_2}e^{-\lambda T}\mathbb E|\hat{X}(T)|^2
	+K_3\left(k_{12}^2+k_{13}^2\right)\mathbb E\int_{0}^{T}\frac{1-e^{-\bar{\lambda}_2 s}}{\bar{\lambda}_2}e^{-\lambda s}|\hat{X}|^2\d s\\
	\leq&\frac{1-e^{-\bar{\lambda}_2T}}{\bar{\lambda}_2}\bigg[\left(k_{17}^2+k_{18}^2\right)e^{-\lambda T}\mathbb E|\hat{X}(T)|^2+K_3\left(k_{12}^2+k_{13}^2\right)\mathbb E\int_{0}^{T}e^{-\lambda s}|\hat{X}|^2\d s\bigg].
\end{align*}
When $\overline{\lambda}_2 > 0$, we can directly obtain \eqref{FBSDE-M2-2} by setting $t=0$
in \eqref{FBSDE-M2-3}. \qed

\subsection{The representations of the adjoint operators $\mathcal L^*$ and $\widetilde{\mathcal L}^*$}\label{A2}
We introduce the following BSDE to obtain explicit representations of the adjoint operators $\mathcal L^*$ and $\widetilde{\mathcal L}^*$. For simplicity, we restrict our attention to the one-dimensional sub-diffusion case $(N=1)$. The results can be extended to the multidimensional sub-diffusion case by similar arguments.
For any $\xi(\cdot)\in L_{\mathbb F^1}^2(0,T;\mathbb R^{n})$ and $\eta\in L_{\mathcal F_T^{a,1}}^2(\Omega;\mathbb R^{n})$, it follows from Theorem 4.5 of \cite{ZhangChen2023, ZCerrata} that the following BSDE admits a unique solution $(p(\cdot),q(\cdot))\in\mathcal M_{\widetilde{\mathbb F}^1}^2[0,T]$.
\begin{align}\label{BSDE}
	\left\{\begin{aligned}
		&\d p(t)=-\Big[\mathbf A(t)^\top p(t)+\xi(t)\Big]\d t + q(t)\d W_1\big(L_1\big((t - a)^+\big)\big),\\
		&p(T)=\eta.
	\end{aligned}\right.
\end{align}
Moreover, there exists a positive constant $L_0=L_0(T,\kappa, \mathbf{A})$, such that
\begin{align}\label{BSDE estimate}
	\mathbb E \Big[\sup_{0\leq t\leq T}|p(t)|^2+\int_0^T|q(t)|^2\d L_1\big((t - a)^+\big)\Big]\leq L_0 \mathbb E\Big[\eta^2+\int_0^T|\xi(t)|^2\d t\Big].
\end{align}
Applying It\^o's formula to $\langle\mathbf x(\cdot), p(\cdot)\rangle$, it follows from \eqref{represent x with operators} that
\begin{align*}
	&\mathbb E\left[\left\langle\widetilde{\mathcal L}(\mathbf{u}(\cdot))+\widetilde{\mathcal S}(\mathbf{x_0}), \eta\right\rangle-\left\langle\mathbf{x_0}, p(0)\right\rangle\right]\\
	=&\mathbb E\int_0^T\left[\left\langle\mathbf u(t), \mathbf B^\top \mathbb{E}\big[p(t)|\mathcal{F}_t^{a,1}\big]+\kappa^{-1}\mathbf D^\top\mathbb{E}\big[q(t)|\mathcal{F}_t^{a,1}\big]\mathbf{1}_{\{\widetilde{R}_1^a(t)=0\}}\right\rangle-\left\langle\mathcal L(\mathbf{u}(\cdot))(t)+\mathcal S(\mathbf{x_0})(t), \xi(t)\right\rangle\right]\d t.
\end{align*}
By taking $\mathbf{x_0}=0$ and $\eta=0$, we have
\begin{align*}
	\mathbb E\int_0^T\left\langle\mathcal L(\mathbf{u}(\cdot))(t), \xi(t)\right\rangle\d t = \mathbb E\int_0^T\left\langle\mathbf u(t), \mathbf B^\top \mathbb{E}\big[p_1(t)|\mathcal{F}_t^{a,1}\big]+\kappa^{-1}\mathbf D^\top\mathbb{E}\big[q_1(t)|\mathcal{F}_t^{a,1}\big]\mathbf{1}_{\{\widetilde{R}_1^a(t)=0\}}\right\rangle\d t,
\end{align*}
where $(p_1(\cdot), q_1(\cdot))$ is the solution of \eqref{BSDE} with $\eta=0$, 
by taking $\mathbf{x_0}=0$ and $\xi=0$, we have
\begin{align*}
	\mathbb E\left\langle\widetilde{\mathcal L}(\mathbf{u}(\cdot)), \eta\right\rangle = \mathbb E\int_0^T\left\langle\mathbf u(t), \mathbf B^\top \mathbb{E}\big[p_2(t)|\mathcal{F}_t^{a,1}\big]+\kappa^{-1}\mathbf D^\top\mathbb{E}\big[q_2(t)|\mathcal{F}_t^{a,1}\big]\mathbf{1}_{\{\widetilde{R}_1^a(t)=0\}}\right\rangle\d t,
\end{align*}
where $(p_2(\cdot), q_2(\cdot))$ is the solution of \eqref{BSDE} with $\xi=0$.
From \eqref{BSDE estimate}, we obtain the bounded linear operators
\begin{align*}
	\left\{\begin{aligned}
		& \mathcal L^* (\xi(\cdot))(t)=\mathbf B(t)^\top \mathbb{E}\big[p_1(t)|\mathcal{F}_t^{a,1}\big]+\kappa^{-1}\mathbf D(t)^\top \mathbb{E}\big[q_1(t)|\mathcal{F}_t^{a,1}\big]\mathbf{1}_{\{\widetilde{R}_1^a(t)=0\}}, \\
		& \widetilde{\mathcal L}^*( \eta)(t)=\mathbf B(t)^\top \mathbb{E}\big[p_2(t)|\mathcal{F}_t^{a,1}\big]+\kappa^{-1}\mathbf D(t)^\top \mathbb{E}\big[q_2(t)|\mathcal{F}_t^{a,1}\big]\mathbf{1}_{\{\widetilde{R}_1^a(t)=0\}}. 
	\end{aligned}\right.
\end{align*}

\end{document}